\documentclass[leqno,11pt]{amsart}
\usepackage{amssymb, amsmath,latexsym,amsfonts,amsbsy, amsthm,esint}
\usepackage{color}
\usepackage{graphicx}
\usepackage{tikz}
\usetikzlibrary{arrows, calc, decorations.markings,intersections, patterns,patterns.meta}
\usepackage{caption}
\usepackage{subcaption}
\usepackage{hyperref}
\usepackage{enumitem}
\usepackage{microtype}
\usepackage{booktabs}

\usepackage{pgfplots}
\pgfplotsset{compat=1.15}
\usepackage{mathrsfs}
\usepackage[foot]{amsaddr}

\makeatletter
\DeclareFontFamily{U}{tipa}{}
\DeclareFontShape{U}{tipa}{m}{n}{<->tipa10}{}

\newcommand{\arc@char}{%
  {\usefont{U}{tipa}{m}{n}\symbol{62}}%
}

\newcommand{\arc}[1]{\mathpalette\arc@arc{#1}}

\newcommand{\arc@arc}[2]{%
  \sbox0{$\m@th#1#2$}%
  \vbox{%
    \hbox{\resizebox{\wd0}{\height}{\arc@char}}%
    \nointerlineskip
    \box0
  }%
}
\makeatother

\let\pa\partial
\let\al\alpha

\let\g\gamma

\let\f\frac

\let\G\Gamma

\let\Om\Omega

\let\e\varepsilon

\let\na\nabla

\newcommand{\BR}{\mathbb R}

\newcommand{\cq}{\mathcal Q}

\newcommand{\F}{\mathcal F}

\newcommand{\T}{\mathcal T}
\newcommand{\cs}{\mathcal S}
\newcommand{\cp}{\mathcal P}

\newcommand{\1}{\mathbf 1}

\DeclareMathOperator{\dist}{dist}

\newcommand{\di}{\operatorname{div}}

\newcommand{\ch}{\mathcal H^2}

\newcommand{\beq}{\begin{equation}}
\newcommand{\eeq}{\end{equation}}
\newcommand{\beqo}{\begin{equation*}}
\newcommand{\eeqo}{\end{equation*}}
\numberwithin{equation}{section}

\theoremstyle{plain}

\newtheorem{theorem}{Theorem}[section]

\newtheorem{lemma}[theorem]{Lemma}
\newtheorem{proposition}[theorem]{Proposition}

\theoremstyle{remark}

\newtheorem{step}{Step}

\newtheorem{rmk}{Remark}[section]

\begin{document}

\title[Entire quadruple junction solution]{An entire minimizing quadruple junction solution for a 3D Allen-Cahn system}

\author{Zhiyuan Geng}
\address{Department of Mathematical Sciences, University of Arkansas, Fayetteville, AR 72701, USA}
\email{zgeng@uark.edu}

\begin{abstract}
We study a vector-valued Allen-Cahn system in $\BR^3$ with four energy wells and equal surface tensions. Without symmetry hypotheses on the potential or the solution, we construct an entire minimizing solution $u$ with a quadruple junction structure at infinity. Moreover, we establish the uniqueness of the blowdown limit and obtain a convergence rate of $O(R^{-\gamma})$ for some $\gamma\in(0,1)$. The proof combines the $\Gamma$-convergence of the rescaled Allen-Cahn energies to the interface perimeter, with the $C^{1,\alpha}$ convergence of blowups of an almost minimizing partition to its tangent cone at a quadruple junction point. 
\end{abstract}


\date{\today}

\maketitle

\section{Introduction}\label{sec:intro}

\subsection{Motivation and background. }
The Allen-Cahn model describes thin transition layers between material phases. Let the order parameter $u$ record the local material state. The free energy density consists of two parts: an elastic energy $|\na u|^2$ which penalizes spatial deformations, and a potential energy $W(u)$ which favors several particular states $\{a_1,a_2,...,a_n\}$, called energy wells. Their competition produces diffuse interfaces where the minimizer $u$ transits from one phase to another. This description of phase transition goes back to van der Waals' capillarity theory \cite{van1979thermodynamic}, while Cahn and his collaborators developed and refined the associated phase separation dynamics in fluids and binary alloys \cite{cahn1958free,allen1972ground}.  

The connection of Allen-Cahn minimizers with the minimal surface theory is made precise by the $\Gamma$-convergence of the rescaled Allen-Cahn energy to the perimeter of sharp interface, see Modica-Mortola \cite{ModicaMortola1977}. The characterization and classification of Allen-Cahn solutions on the entire space $\BR^n$, particularly its relation to Bernstein-type problems for minimal surface, has been a central topic in the fields of PDE and geometric analysis. A simple example of an entire minimizing solution of the scalar Allen-Cahn equation
\begin{equation*}
    \Delta u+u-u^3=0,\qquad u:\BR^n\to\BR, 
\end{equation*}
is given by $u(x)=\tanh(x_n/\sqrt{2})$, whose level sets are parallel hyperplanes. Here the potential $W=\f{(1-u^2)^2}{4}$. The famous conjecture of De Giorgi \cite{DeGiorgi1979} asserts that for $n\leq 8$, any bounded entire solution which is strictly monotone in one direction must be one-dimensional. When the monotonicity assumption is replaced by minimality, Savin \cite{Savin2009} proved the 1D symmetry for $n\leq 7$. It is natural to ask a question in the opposite direction: given an area minimizing cone, can one find an entire minimizing solution whose nodal set is asymptotic to that cone at infinity? An affirmative answer was provided by Liu-Wang-Wei \cite{LiuWangWei2017} for Lawson cones in $\BR^n$, $n\geq 8$.

In the vector-valued case, when the potential has several energy wells, the corresponding sharp interface problem is a weighted minimal partition problem \cite{Baldo1990}. The weight associated with the interface between two phases (also called surface tension) is the minimal energy of a 1D connection of two wells. An interesting feature of this problem, which also distinguishes it from the scalar case, is that singular minimal cones already appear in dimensions two and three.

In the case of equal surface tensions, the minimal cones in dimensions two and three are already classified.  In $\BR^2$, the only possible minimal cones are a straight line and the triple junction consisting of three rays meeting at $120^\circ$. In the celebrated work of Jean Taylor \cite{Taylor1976} on soap films in $\BR^3$, it was proved that a two-dimensional almost minimal set in the sense of Almgren \cite{Almgren1976} has only three possible tangent cones, namely a plane, the Y-shaped cone which refers to the Cartesian product of a planar triple junction with $\BR$, and the T-shaped cone, which is the cone over the edges of a regular tetrahedron which partitions $\BR^3$ into four identical sectors. In \eqref{def:xi_i} and \eqref{def:T cone}, we give the detailed expression of the T-shaped cone.  We also refer interested readers to Lawlor and Morgan \cite{LawlorMorgan1994} for an elegant proof of its minimality by the technique of paired calibration. The classification of minimal cones naturally leads to the following question:
\begin{align*}
    &\text{Can one construct an entire minimizing solution of the Allen-Cahn system whose}\\
    &\text{asymptotic behavior at infinity is prescribed by a minimal cone, such as the}\\
    &\text{planar triple junction or the T-shaped cone in $\BR^3$?}
\end{align*}

Some efforts have been made towards answering the above question. For the 2D case, Bronsard, Gui and Schatzman \cite{BGS1996} first constructed an entire solution with the triple junction asymptotic at infinity by minimizing in the class of equivariant maps under the symmetries of an equilateral triangle. Under the weaker assumption of rotational symmetry, Fusco \cite{Fusco2024} constructed planar $N$-junction solutions. Without any symmetry hypotheses, Alikakos and the author \cite{AG2024}, and independently Sandier and Sternberg \cite{SS2024}, established the existence of a minimizing solution with a triple junction structure at infinity. The author further proved the uniqueness of the blowdown limit in \cite{Geng2025Uniqueness} and studied the asymptotic 1D symmetry along each leg of the triple junction in \cite{Geng2025Rigidity}. For the degenerate case when one surface tension equals the sum of the other two, Bronsard, Sandier and Sternberg \cite{BSS2026} proved that every entire minimizing solution in $\BR^2$ is one-dimensional. More recently, Alikakos, Fusco and the author \cite{AFG2026} constructed a planar minimizing four-junction solution under suitable assumptions of unequal surface tensions. We point out that most of these recent constructions of planar minimizers rely on estimates that are specific to 2D. Therefore the 3D construction requires new ideas. 

For the 3D case, an Allen-Cahn solution resembling the $\mathrm{Y}$-shaped cone is easily given by setting $u(x_1,x_2,x_3)=v(x_1,x_2)$, where $v$ is a planar triple junction solution. Under symmetry hypotheses with respect to the regular tetrahedron, Gui and Schatzman \cite{GuiSchatzman2008} constructed an entire solution connecting four phases at infinity. For more general constructions of equivariant solutions we refer to \cite{Alikakos2012,BFS2017,afs-book}. It remains open whether these equivariant solutions are stable under general asymmetric perturbations. Recently, Adimurthi and Sternberg \cite{AdimurthiSternberg2026} constructed, on a 3D bounded domain $\Om$, a sequence of local minimizers of the vector-valued Allen-Cahn energy converging to a T-shaped cone. They also raised the question of constructing an entire minimizing solution with a quadruple junction structure at infinity. In the present paper, we construct such a solution without symmetry hypotheses on the potential or the solution. Furthermore, we prove the uniqueness of the blowdown limit and establish an algebraic convergence rate. This completes the construction of entire minimizing solutions of the Allen-Cahn system resembling 2D and 3D minimal cones.

\subsection{Mathematical formulation and main results. }
We consider the following vector-valued  Allen-Cahn system in $\mathbb{R}^3$
\begin{equation}\label{eq:AC}
    \Delta u-DW(u)=0,\qquad u: \BR^3\to\BR^m,
\end{equation}
for some $m\geq 2$. \eqref{eq:AC} is the Euler-Lagrange equation associated with the Allen-Cahn energy 
\begin{equation*}
    J(u,\Om)= \int_{\Om} \left(\f12|\na u|^2+W(u)\right)\,dx,
\end{equation*}
for an open set $\Omega\subset \BR^3$. We assume the following hypotheses on the non-negative potential $W$.
\begin{enumerate}
    \item[($\mathrm{H_1}$)] $W\in C^3(\BR^m;[0,\infty))$, $\{z: W(z)=0\}=\{a_1,a_2,a_3,a_4\}\subset \BR^m$. $a_i$ is called an energy well. The Hessian matrix $D^2W(a_i)$ is positive definite for $1\leq i\leq 4$. Moreover, there exists $M_0>0$ such that $z\cdot DW(z)\geq 0$ when $|z|\geq M_0$. 
    \item[($\mathrm{H_2}$)] For any pair $p,q\in \BR^m$, define the metric 
    \begin{equation}\label{def:dist}
       d_W(p,q):=\inf_{\substack{\g\in \mathrm{AC}([0,1];\BR^m)\\ \g(0)=p,\,\g(1)=q}} \int_0^1 \sqrt{2W(\g)}|\g'|\,dt,
    \end{equation}
    which represents the minimal energy cost from $p$ to $q$. We assume equal energy cost between any two energy wells:
    \begin{equation*}
        d_W(a_i,a_j)=1,\quad \text{ for }i\neq j.
    \end{equation*}
    For each pair $i\neq j$, there is a minimizing heteroclinic connection $U_{ij}\in W^{1,2}_{loc}(\BR;\BR^m)$ satisfying 
    \begin{align*}
   &U_{ij}''=DW(U_{ij}),\quad \f12|U_{ij}'|^2=W(U_{ij}),\quad U_{ij}(-\infty)=a_i,\  \ U_{ij}(\infty)=a_j,\\
   &\qquad\qquad \int_{-\infty}^\infty \left(\f12|U'_{ij}|^2+W(U_{ij})\right)\,dx=d_W(a_i,a_j)=1.
    \end{align*}
\end{enumerate}

For an open set $\Omega\subset \BR^3$, define the rescaled energy
\begin{equation}\label{def:rescaled ene}
    J_R(v,\Omega):= \int_\Omega e_R(v)\,dx, \quad \text{where }\ e_R(v)=\f1{2R}|\na v|^2+RW(v),\ \ v\in H^1_{loc}(\Om;\BR^m).
\end{equation}
A bounded map $u\in H^1_{loc}(\BR^3;\BR^m)$ is called an \emph{entire minimizing solution} of \eqref{eq:AC} if for every bounded domain $\Om$,
\begin{equation*}
    J(u,\Om)\leq J(u+\varphi,\Om),\quad \forall \varphi\in H_0^1(\Om;\BR^m).
\end{equation*}

In the four-phase setting of current paper, denote by $\mathcal{P}=\{P_1,P_2,P_3,P_4\}$ a four-partition of $\BR^3$ such that each $P_i$ has locally finite perimeter, and  
\begin{equation*}
    \sum_{i=1}^4 \1_{P_i}=1\quad \text{a.e. in }\BR^3.
\end{equation*}
Here we allow some $P_i$ to be empty. Write the associated map as
\begin{equation*}
u_\cp=\sum_{i=1}^4 a_i\1_{P_i}.     
\end{equation*}
The sharp interface functional is the perimeter of the interface, which locally writes
\begin{equation}\label{def:interface perm}
    J_0(\mathcal{P},\Omega):= \sum_{i<j} \ch(\pa^* P_i\cap\pa^* P_j\cap\Om), \quad \Om\subset \BR^3.
\end{equation}
In particular, we call $\mathcal{P}$ a \emph{minimizing partition} of $\BR^3$ if for every bounded domain $\Omega$,
\begin{equation}\label{def:entire min par}
    J_0(\mathcal P,\Om)\leq J_0(\mathcal{Q},\Om),\quad \forall \mathcal{Q} =\mathcal P \text{ a.e. outside some compact }K\Subset \Om.
\end{equation}

We are particularly interested in the following tetrahedral quadruple partition. Set 
\begin{equation}\label{def:xi_i}
    \xi_1=(0,0,1),\quad \xi_2=(\frac{2\sqrt2}{3},0,-\f13),\quad \xi_3=(-\frac{\sqrt2}{3},\f{\sqrt6}{3},-\f13),\quad \xi_4=(-\frac{\sqrt2}{3},-\f{\sqrt6}{3},-\f13)
\end{equation}
to be the vertices of a regular tetrahedron centered at the origin. Define the quadruple partition $\T=\{T_1,T_2,T_3,T_4\}$ as
\begin{equation}\label{def:T cone}
    T_i:=\{x\in\BR^3: \xi_i\cdot x>\xi_j\cdot x,\,\forall j\neq i\}. 
\end{equation}
Denote by $u_\T\in \mathrm{BV}_{loc}(\BR^3;\{a_1,a_2,a_3,a_4\})$ the associated quadruple junction map 
\begin{equation*}
    u_\T=\sum_{i=1}^4 a_i\1_{T_i}.  
\end{equation*}
For any orthogonal transformation $Q\in O(3)$, denote by $Q\T$ the partition determined by $(Q\xi_i)_{i=1}^4$. 

We state our main theorem below.

\begin{theorem}\label{thm:main}
    Assume $W$ satisfies ($\mathrm{H}_1$) and ($\mathrm{H}_2$). There exists a bounded entire minimizing solution $u$ of \eqref{eq:AC} such that 
    \begin{equation}\label{main thm:blowdown}
        u_R(x)\,\longrightarrow \,u_\T\quad \text{in }L^1_{loc}(\BR^3),\ \ \text{as }R\to\infty.
    \end{equation}
    Here $u_R(x):=u(Rx)$. Moreover, there exist $\gamma\in (0,1)$, $C,R_0>0$, such that 
    \begin{equation}\label{main thm:conv rate}
        \|u_R-u_\T\|_{L^1(B_1)}\leq CR^{-\g},\ \ \forall R>R_0.
    \end{equation}

\end{theorem}

We briefly outline the idea of the proof. Let $v_R$ minimize $J_R$ in $B_1$ with Dirichlet boundary data resembling the quadruple junction restricted to a sphere. By $\Gamma$-convergence argument,
\begin{equation*}
v_R\to u_\T \quad\text{in }L^1(B_1).    
\end{equation*}
It is natural to consider the blowup limit of $v_R(x_0+x/R)$ by letting $R\to\infty$. The challenge is how to choose a suitable blowup center $x_0$, such that all the four phases appear in an $O(R^{-1})$ neighborhood of $x_0$. Here the key observation is the persistence of the quadruple junction structure when passing to a smaller scale (Lemma~\ref{lem:persist 4-junction}). More precisely, if $\|v_R-u_\T\|_{L^1(B_1)}\leq\e\ll 1$, then for some $z$ close to the origin and some orthogonal transformation $Q\in O(3)$,
\begin{equation*}
     \|v_R(z+\theta\,\cdot)-u_{Q\T}\|_{L^1(B_1)}\leq\e,
\end{equation*}
where $\theta$ is a small scaling parameter independent of $R$. Repeat this procedure on balls of radii $\theta,\theta^2,\ldots$, until reaching the stopping scale $\theta^K=O(R^{-1})$. Let $z_1,\ldots,z_K$ denote the successive centers. $|z_K-z_k|$ is small compared with $\theta^k$ for each $k$, which implies that after recentering at $z_K$, we can guarantee a positive definite volume fraction of each phase at all the intermediate scales. This property transfers to the entire minimizing solution $u$ obtained by taking a blowup limit of $v_R(z_K+x/R)$, which means one can see all the four phases (each occupying a positive definite portion of volume) at all large scales. Then we infer that any blowdown limit of $u$ is necessarily a quadruple partition according to the classification of 3D entire minimizing partitions. 

So far we only know that for some $Q_R\in O(3)$,
\begin{equation*}
    \|u_R-u_{Q_R\T}\|_{L^1(B_1)}=o(1),   
\end{equation*}
which leaves the possibility that the tetrahedron may slowly rotate as $R$ increases. Indeed, since $u_{2R}(x/2)=u_R(x)$, we have that $u_{Q_R\T}$ and $u_{Q_{2R}\T}$ are close to each other in $L^1(B_1)$. However, the errors may accumulate as we double the radius $R$ each time, thus making the blowdown limit depend on the sequence of radii. Therefore, it suffices to improve the $o(1)$ closeness to $O(R^{-\gamma})$ closeness for some $\gamma\in(0,1)$ to establish the uniqueness of the blowdown limit. Such an estimate was obtained for the planar junction solutions in \cite{Geng2025Uniqueness,AFG2026}, where the $O(R^{-\gamma})$ closeness of approximating junctions follows from the sharp energy lower and upper bounds, which in turn are based on a delicate slicing argument only available in 2D.  

The major technical highlight is Proposition~\ref{prop:appr by almost min par}, where we approximate $u_R$ by an almost minimizing partition $\cp_R$ with an $O(R^{-1/4})$ error in $L^1(B_1)$. We consider a minimization problem, where the energy consists of the weighted perimeter of a partition and a penalty for $L^1$ distance from $u_R$. Denote a minimizer by $\cp_R$. The first energy term implies the almost minimality of $\cp_R$, while the second term keeps $\cp_R$ close to $u_R$. We perform two comparisons to estimate the minimal energy, which controls $\|u_R-u_{\cp_R}\|_{L^1}$. Based on $u_R$, we construct a partition $\F_R$ by selecting suitable level sets in the diffuse interface where only two phases appear. Conversely, starting from $\cp_R$, we use the 1D heteroclinic connections $U_{ij}$ across the regular interfaces to get a diffuse recovery map $v_R$, which also serves as a competitor for $u_R$. Finally, these comparisons lead to a chain of inequalities: 
\begin{align*}
    J^w_R(u_R)&\leq J^w_R(v_R)+O(R^{-1/4})\qquad (\text{minimality of }u_R)\\
    &\leq J^w_0(\cp_R)+O(R^{-1/4})\qquad (v_R \text{ is a recovery map for }\cp_R)\\
    &\leq J_0^w(\F_R)+O(R^{-1/4})\qquad (\text{almost minimality of }\cp_R)\\
    &\leq J_w^R(u_R)+O(R^{-1/4}).\qquad (\F_R \text{ approximates }u_R) 
\end{align*}
Here the superscript $w$ is a cutoff function to localize the integrals. The $L^1$ distance between $u_R$ and $\cp_R$ is controlled by these $O(R^{-1/4})$ errors.

Then we invoke the improved convergence theorem of Leonardi and Maggi \cite{LeonardiMaggi2017} for almost minimizing clusters. Near its quadruple junction point $z_R$, $\cp_R$ is a $C^{1,\alpha}$ perturbation of its tangent tetrahedral cone $A_R\T$ for some $A_R\in O(3)$, with estimates independent of $R$. This implies that on $B_r(z_R)$, the interfaces of $\cp_R$ deviate from the sharp interface $z_R+\pa (A_R\T)$ by at most $Cr^{1+\alpha}$, which gives an $O(r^\alpha)$ error after rescaling to the unit ball. Utilizing the closeness of $u_R$ to $u_{Q_R\T}$ obtained in the existence result and the $L^1$ approximat ion of $u_R$ by $u_{\cp_R}$, we show that $|z_R|=O(R^{-1/12})$. We next choose $r=R^{-1/24}\gg |z_R|$ such that both the displacement of the junction and the approximation errors remain small after rescaling. Therefore, we have
\begin{equation*}
   \|u_{Rr}-u_{A_R\T}\|_{L^1(B_1)}\leq C\left(r^\alpha+\frac{|z_R|}{r}+\frac{R^{-1/4}}{r^3}\right)\leq CR^{-\alpha/24}, 
\end{equation*}
where the three terms in the parentheses represent local distance of $\cp_R$ to the tangent cone $A_R\T$, displacement of the junction point, and distance of $u_{R}$ to $\cp_R$ respectively. This updates the previous $o(1)$ estimate of distance between $u_R$ and approximating cones to $O(R^{-\gamma})$, which allows the error of the approximating cones at scales $R$ and $2R$ to be summable over all dyadic scales. The uniqueness of the blowdown limit follows immediately. 

The paper is organized as follows. In Section \ref{sec:preliminary} we prove the compactness results and energy density estimates for entire minimizers. An entire minimizing solution with a quadruple junction structure along any sequence of radii $R_i\to\infty$ is constructed in Section \ref{sec:existence}. In Section \ref{sec:uniqueness} we construct the approximation of $u_R$ by an almost minimizing partition $\cp_R$ and complete the proof of the uniqueness of the blowdown limit and the convergence rate in Theorem \ref{thm:main}.

\section{Preliminaries}\label{sec:preliminary}

The following rough energy upper bound follows directly by a simple energy comparison. 
\begin{lemma}\label{lem:rough upper bdd}
    Let $\Om$ be an open domain in $\BR^3$. Assume $v\in H^1_{loc}(\Om;\BR^m)$ is a bounded local minimizer of $J_R(\cdot,\Om)$ (for some $R\geq 1$)  with respect to compactly supported perturbations, satisfying $|v|\leq M_0$. Then there exists a constant $C=C(W,M_0)$ such that 
    \begin{equation}\label{rough bdd}
        J_R(v,B_r(x))\leq Cr^2,\quad \text{for every }r>\f1R,\ B_{r+\f1R}(x)\subset\Om.
    \end{equation}
\end{lemma}
\begin{proof}
    Since $v$ locally minimizes $J_R(\cdot,\Om)$, $v$ satisfies the system $\Delta v=R^2 DW(v)$. The uniform bound $|v|\leq M_0$ and standard elliptic regularity theory imply $|\nabla v|\leq CR$ in $B_r(x)$ when $B_{r+\f1R}(x)\subset \Om$. Consider the competitor $w\in H_{loc}^1(\Om;\BR^m)$ defined by
    \begin{equation*}
        w=\begin{cases}
            a_1, & \text{in }B_{r-\frac{1}{R}}(x),\\
            \text{linearly interpolates between $v|_{\pa B_r}$ and $a_1$}, & \text{in } B_r(x)\setminus B_{r-\frac{1}{R}}(x),\\
            v, &\text{in }\Om\setminus B_r(x).
        \end{cases}
    \end{equation*}
    The minimality of $v$ then implies 
    \begin{align*}
        J_R(v,B_r(x))&\leq J_R(w,B_r(x)) \\
        &\leq \int_{B_r(x)\setminus B_{r-\frac1R}(x)}\left(\frac1{2R}|\na w|^2+RW(w)\right)\,dx\\
        &\leq |B_r(x)\setminus B_{r-\frac1R}(x)| \cdot(CR)\leq Cr^2. 
    \end{align*}
\end{proof}

Next we establish the following compactness result for minimizers of $J_R$ as $R\to\infty$.

\begin{proposition}\label{prop:compactness}
    Let $\Om\subset \BR^3$ be open and take a sequence of radii $R_j\to\infty$. Let $v_j$ minimize $J_{R_j}(v_j;\Om)$ with respect to compactly supported perturbations in $\Om$. Assume there exists a universal constant $M_0$ such that $\|v_j\|_{L^\infty(\Om)}\leq M_0$ for every $j$. Then, upon passing to a subsequence which still denoted by $v_j$, there exists a locally minimizing partition $\mathcal{P}=(P_i)_{i=1}^4$ of $\Omega$ such that 
    \begin{equation*}
    \begin{split}
    & \qquad   v_j\to u_{\cp}=\sum_{i=1}^4a_i\1_{P_i}\quad \text{in }L_{loc}^1(\Om),\\
    & e_{R_j}(v_j)\,dx\to J_0(\cp,\cdot)\quad \text{in the sense of measures}.    \end{split}    
    \end{equation*}
\end{proposition}
\begin{proof}
    We follow closely the argument in \cite{Baldo1990}. For the metric $d_W$ defined by \eqref{def:dist}, it is well known that (see for instance \cite[Proposition 2.1]{Baldo1990})
    \begin{equation}\label{BV norm eR}
        |\na d_W(a_i,v_j)|\leq \sqrt{2W(v_j)}|\na v_j|\leq e_{R_j}(v_j), \quad \forall i.
    \end{equation}
    Fix an open set $K\Subset \Om$. Lemma \ref{lem:rough upper bdd} implies that $J_{R_j}(v_j,K)$ are uniformly bounded, which further gives the uniform boundedness of $d_W(a_i,v_j)$ in $\mathrm{BV}(K)$ for any $i,j$. Then we are in the position to invoke the compactness argument of Baldo \cite[Proposition 4.1]{Baldo1990} to show that there is a partition $\cp=(P_i)_{i=1}^4$ of locally finite perimeter in $\Om$ such that
    \begin{align*}
        &v_j\to u_{\cp}=\sum_{i=1}^4a_i\1_{P_i}\quad \text{in }L_{loc}^1(\Om),\ \text{along a subsequence},\\
        & \mu:=\liminf e_{R_j}(v_j)\,dx \geq J_0(\cp,\cdot) \ \ \text{as Radon measures}.
    \end{align*}
It remains to show that $\mu=J_0(\cp,\cdot)$ and $\cp$ is minimizing. Fix a ball $B_r(x)\Subset\Om$ and let $\mathcal Q$ agree with $\cp$ outside a compact subset of $B_r(x)$. By the construction in \cite[proof of (2.9)]{Baldo1990}, there exists a uniformly bounded recovery sequence $u_j\to u_{\mathcal Q}$ in $L^1(B_r(x))$ such that
\begin{equation*}
\limsup_{j\to\infty} J_{R_j}(u_j,B_r(x))\leq J_0(\mathcal Q,B_r(x)).
\end{equation*}
Choose $\delta>0$ such that $\mathcal Q=\cp$ on $B_r(x)\setminus\overline{B_{r-\delta}(x)}$. Since $v_j\to u_\cp$ and $u_j\to u_\cq$ in $L^1(B_r(x))$, we have 
\begin{equation*}
\lim_{j\to\infty}\int_{B_r(x)\setminus\overline{B_{r-\delta}(x)}} |u_j-v_j|\,dx=0.
\end{equation*}
For sufficiently large $j$, one can find
$s_j\in(r-\delta+\frac{1}{R_j},r-\frac{1}{R_j})$ such that
\begin{equation*}
    \int_{\pa B_{s_j}(x)} \left(e_{R_j}(v_j)+e_{R_j}(u_j)\right)\,d\ch
    \leq \frac{C}{\delta},\qquad
    \int_{\pa B_{s_j}(x)} |u_j-v_j|\,d\ch=o(1).
\end{equation*}
Set $\lambda_j=\f{s_j-\f{2}{R_j}}{s_j}=1-O(\f{1}{R_j})$. Define 
\begin{equation*}
    w_j(x+y)=\begin{cases}
        u_j(x+\f{y}{\lambda_j}), & |y|<s_j-\f{2}{R_j},\\
        v_j(x+y), & |y|>s_j,\\
        \text{linearly interpolation between } u_j|_{\pa B_{s_j}},\, v_j|_{\pa B_{s_j}}, & s_j-\f{2}{R_j}\leq |y|\leq s_j.  
    \end{cases}
\end{equation*}
 Since $u_j,v_j$ are uniformly bounded and $W$ is locally Lipschitz,
\begin{align*}
    &J_{R_j}(w_j,B_{s_j}(x)\setminus B_{s_j-\f{2}{R_j}}(x) )\\
    &\qquad\leq C\left[\frac{1}{R_j}\int_{\pa B_{s_j}(x)}\left(e_{R_j}(v_j)+e_{R_j}(u_j)\right)\,d\ch+\int_{\pa B_{s_j}(x)}|u_j-v_j|\,d\ch\right]=o(1).
\end{align*}
The compression of $u_j$ on $B_{s_j}(x)$ to the smaller ball $B_{s_j-\f{2}{R_j}}(x)$ multiplies the Dirichlet energy and potential term by $\lambda_j$ and $\lambda_j^3$, respectively. Consequently, the minimality of $v_j$ implies 
\begin{equation*}
    J_{R_j}(v_j,B_{r-\delta}(x))
    \leq J_{R_j}(v_j,B_{s_j}(x))
    \leq J_{R_j}(u_j,B_{s_j}(x))+o(1)
    \leq J_{R_j}(u_j,B_r(x))+o(1).
\end{equation*}
Letting first $j\to\infty$ and then $\delta\downarrow 0$ leads to
\begin{equation}\label{eq:minimality of cp}
    J_0(\cp,B_r(x))\leq \mu(B_r(x))\leq J_0(\mathcal Q,B_r(x)),
\end{equation}
which implies the minimality of $\cp$ immediately. Taking $\mathcal Q=\cp$ gives $J_0(\cp,\cdot)=\mu$ in $\Om$, which completes the proof.   
\end{proof}

For a four-partition $\cp=(P_i)_{i=1}^4$ in $\BR^3$, define the interface $\pa\cp$ by 
\begin{equation*}
\pa\cp=\overline{\bigcup_{i<j}\left(\pa^* P_i\cap\pa^* P_j\right)}.  
    \end{equation*}
We have the following classification result.
\begin{lemma}\label{lem:cla min par}
     Assume $\cp$ is a minimizing partition in $\BR^3$. Then up to  translations and orthogonal transformations, $\cp$ (or $\pa\cp$) has one of the following four forms:
\begin{enumerate}
    \item One-phase: $\pa\cp=\emptyset$.
    \item Two-phase: $\pa\cp$ is a plane.
    \item triple junction (Y-shaped cone): $\pa\cp$ consists of three half-planes meeting at $120^\circ$ along a straight axis.
    \item quadruple junction (T-shaped cone): $\cp=(T_i)_{i=1}^4$ defined in \eqref{def:T cone}. 
\end{enumerate}
\end{lemma}

\begin{proof}
    Since $\cp$ is a minimizing partition in $\BR^3$, it is straightforward to check that $\pa\cp$ is a 2D Mumford-Shah minimal set in the sense of David \cite[Definition 1.4]{david2009holder}. The classification of $\cp$ follows directly from \cite[Theorem 1.9]{david2009holder}.
\end{proof}

Define the energy densities for the Allen-Cahn functional $J=J_1$ and the sharp interface perimeter \eqref{def:interface perm} by
\begin{align}
    \label{density for ac} \Theta(u,x,r)&:=\frac{1}{r^2} J(u,B_r(x)),\\
    \label{density for per}\Theta_0(\cp,x,r)&:=\frac{1}{r^2} J_0(\cp,B_r(x)).
\end{align}

For the minimizing partitions described in Lemma \ref{lem:cla min par}, the densities at infinity $\lim\limits_{r\to\infty} \Theta_0(\cp,x,r)$ are 
\begin{equation*}
    0,\quad \pi,\quad \frac{3\pi}{2},\quad 6\arcsin\frac{\sqrt6}{3},
\end{equation*}
respectively. Moreover, $\Theta_0(\cp,x,r)$ is a non-decreasing function in $r$, see \cite[Proposition 5.16]{david2009holder}. Unfortunately, the monotonicity of energy density does not hold for Allen-Cahn density $\Theta$ in the vector-valued setting. Instead, we will use the comparison in Lemma \ref{lem:comp density 2 scales}.

The next lemma provides the uniform compactness result for varying centers and scales.
\begin{lemma}\label{lem:uniform compactness}
    Given $L>1$ and $\delta>0$, there exists $R_0=R_0(W,M_0,L,\delta)$ such that for any entire minimizing solution with $|u|\leq M_0$, $x\in\BR^3$ and $r\geq R_0$, there is a minimizing partition $\mathcal{Q}$ of $\BR^3$, which belongs to one of the four profiles in Lemma \ref{lem:cla min par} up to a rigid motion, satisfying
    \begin{equation}\label{uniform L1 conv}
        \int_{B_{2L}} |u(x+ry)-u_{\mathcal Q}(y)|\,dy< \delta,
    \end{equation}
    \begin{equation}\label{uniform ene density conv}
        \sup\limits_{y\in \bar{B}_L,\, L^{-1}\leq s\leq L}|\Theta(u,x+ry,sr)-\Theta_0(\mathcal Q, y,s)|< \delta.
    \end{equation}
\end{lemma}

\begin{proof}
    Assume by contradiction that there is a sequence $(u_j,x_j,r_j)_{j=1}^\infty$ such that  $r_j\to\infty$, $|u_j|\leq M_0$ and assume that for every $j$, we cannot find a minimizing partition $\mathcal{Q}$ of $\BR^3$ satisfying both \eqref{uniform L1 conv} and \eqref{uniform ene density conv}. 

    Set $w_j=u_j(x_j+r_j\cdot)$. We apply Proposition \ref{prop:compactness} to obtain the existence of $\mathcal{Q}_0$, which is a minimizing partition in $\BR^3$ classified in Lemma \ref{lem:cla min par}, such that along a subsequence,
    \begin{equation*}
        w_{j_k}\xrightarrow{L^1_{loc}(\BR^3)} u_{\mathcal Q_0},\qquad e_{r_{j_k}}(w_{j_k})\,dx \to J_0(\mathcal Q_0,\cdot)\  \text{ in measures.}
    \end{equation*}
Therefore \eqref{uniform L1 conv} and \eqref{uniform ene density conv} hold for sufficiently large $k$ and $\mathcal Q=\mathcal Q_0$, yielding a contradiction. 
\end{proof}

Next lemma compares the large scale energy densities of entire minimizing solutions.
\begin{lemma}\label{lem:comp density 2 scales}
    For any $\e>0$, there exists $R=R(W,M_0,\e)$ such that for any entire minimizing solution $u$ of the functional $J$ satisfying $|u|\leq M_0$, all $x\in\BR^3$, $r_2>r_1>R$, it holds that 
    \begin{equation}\label{ineq:comp density}
        \Theta(u,x,r_2)\geq \Theta(u,x,r_1)-\e.
    \end{equation}
\end{lemma}
\begin{proof}
Suppose such $R$ does not exist. Then one can find a sequence of bounded entire minimizing solutions $u_j$, $r_2^j\to \infty$, $r_1^j\to\infty$, $x_j\in \BR^3$, such that
\begin{equation*}
    |u_j|\leq M_0,\quad r_2^j>r_1^j,\quad \Theta(u_j,x_j,r_2^j)<\Theta(u_j,x_j,r_1^j)-\e.
\end{equation*}
By \eqref{rough bdd} we may assume 
\begin{equation*}
    \lim_{j\to\infty}\Theta(u_j,x_j,r_2^j)=\alpha,\quad \lim_{j\to\infty}\Theta(u_j,x_j,r_1^j)=\beta,\quad \alpha\leq \beta-\e.
\end{equation*}
Moreover, \eqref{uniform ene density conv} in Lemma 2.4 and the monotonicity of $\Theta_0$ in $r$ together imply that $ \f{r_2^j}{r_1^j}\to\infty$.

Fix a constant $\g\in (\al+\frac{\e}{4},\beta-\frac{\e}{4})$ such that $\gamma\notin \{0,\pi,\frac{3\pi}{2},6\arcsin\f{\sqrt6}{3}\}$. By continuity of $\Theta(u_j,x_j,\cdot)$ in $r$, one can always choose 
\begin{equation*}
    s_j:=\max\{s: r_1^j<s<r_2^j,\ \   \Theta(u_j,x_j,s)=\gamma\}.
\end{equation*}
The definition of $s_j$ implies for any $r\in (s_j,r_2^j)$,
\begin{equation}\label{ineq1 com den}
    \Theta(u_j,x_j,r)<\gamma. 
\end{equation}
Moreover, we have $\f{r_2^j}{s_j}\to \infty$ due to the same reasoning that gives $\f{r_2^j}{r_1^j}\to\infty$.  

By Proposition \ref{prop:compactness}, there exists a minimizing partition $\mathcal{P}$ of $\BR^3$ such that 
\begin{equation*}
    u_j(x_j+s_j\,\cdot)\xrightarrow{L_{loc}^1(\BR^3)} u_{\cp}, \quad \Theta(u_j,x_j,s_jr)\to \Theta_0(\mathcal{P},0,r),\ \forall r\geq 1.
\end{equation*}
This convergence of energy density, together with \eqref{ineq1 com den}, $\f{r_2^j}{s_j}\to\infty$ and monotonicity of $\Theta_0$, implies that 
\begin{equation*}
    \lim_{r\to\infty}\Theta_0(\mathcal{P},0,r)=\gamma\,\notin\{0,\pi,\frac{3\pi}{2},6\arcsin\f{\sqrt6}{3}\},
\end{equation*}
which yields a contradiction.
\end{proof}

\section{Entire minimizing solution with a quadruple junction blowdown}\label{sec:existence}

We begin by considering the minimization of $J_R(u,B_1)$ subject to Dirichlet boundary condition with a quadruple junction structure. Recall that $\T$ is the minimal cone with four phases defined in \eqref{def:xi_i} and \eqref{def:T cone}. By the classical construction of a recovery sequence by Baldo \cite[Section 3]{Baldo1990}, there exist maps $w_R\in H^1(B_2;\BR^m)$ such that 
\begin{equation*}
    w_R\xrightarrow{L^1(B_2)} u_\T,\qquad J_R(w_R,B_2)\to J_0(\T;B_2),\qquad |w_R|\leq M_0.
\end{equation*}
Let $v_R\in H^1(B_1;\BR^m)$ minimize $J_R(\cdot,B_1)$ subject to the Dirichlet boundary condition $v_R=w_R$ on $\pa B_1$, then extend $v_R$ to $B_2$ by setting $v_R=w_R$ on $B_2\setminus B_1$. 

\begin{lemma}\label{lem:Dmin L1 conv}
    $v_R\in H^1(B_2;\BR^m)$ defined above satisfies
    \begin{equation*}
        v_R\xrightarrow{L^1(B_2)}u_\T,\qquad J_R(v_R,B_2)\to J_0(\T;B_2),\qquad |v_R|\leq M_0.
    \end{equation*}
\end{lemma}

\begin{proof}
    First we can derive $|v_R|\leq M_0$ using hypothesis $(\mathrm{H}_1)$ and an orthogonal projection onto $\{|x|\leq M_0\}$. It suffices to show the $L^1$ convergence of $v_R$ to $u_\T$, as well as the convergence of the associated energy. Note that the minimality of $v_R$ within $B_1$ gives 
    \begin{equation*}
        J_R(v_R,B_2)\leq J_R(w_R,B_2)\to J_0(\T,B_2).
    \end{equation*}
    For any sequence $R_j\to\infty$, we invoke the compactness argument in \cite[Proposition 4.1]{Baldo1990} again to find a partition $\cp=(P_i)_{i=1}^4$ of $B_2$ such that, up to a further subsequence, 
    \begin{equation*}
       v_{R_j}\xrightarrow{L^1(B_2)} u_\cp, \quad \liminf J_{R_j}(v_{R_j},B_2)\geq J_0(\cp,B_2).
    \end{equation*}
    Since $v_R=w_R$ on $B_2\setminus B_1$, $\cp=\T$ on $B_2\setminus B_1$. It follows from the minimality of $\T$ that 
    \begin{equation*}
        J_0(\T,B_2)\leq J_0(\cp,B_2)\leq \liminf J_{R_j}(v_{R_j},B_2) \leq \limsup J_{R_j}(v_{R_j},B_2)=J_0(\T,B_2).
    \end{equation*}
    Thus $\cp$ and $\T$ have the same perimeter in $B_2$, and $\cp=\T$ outside $B_1$, which implies that $\cp$ (after extending by $\T$ to $\BR^3$) is also an entire minimizing partition. Lemma \ref{lem:cla min par} then yields $\cp=\T$. Since the sequence $R_j$ is arbitrarily chosen, the proof of the lemma is complete. 
\end{proof}

Next we show that if $v_R$ is closely approximated by a quadruple junction $\T$ on $B_1$, then it stays close to another quadruple junction at a smaller scale. In other words, the quadruple junction structure persists when we zoom in near the junction region. 

\begin{lemma}\label{lem:persist 4-junction}
    For any $\e$ sufficiently small, there exist $\theta\in (0, \f1{32})$ and $R_0$ such that the following holds. Suppose $v$ minimizes $J_R(\cdot, B_1)$ for some $R>R_0$ and satisfies
    \begin{equation}\label{cond:lemma persist}
        |v|\leq M_0,\quad \int_{B_1}|v-u_{\T}|\,dx\leq\e.
    \end{equation}
    Then there exist $z\in B_{\f1{32}}$ and $Q\in O(3)$ such that 
    \begin{equation*}
        \int_{B_1} |v(z+\theta y)-u_{Q\T}|\,dy\leq \e.
    \end{equation*}
\end{lemma}

\begin{proof}
Fix $\e>0$ sufficiently small and suppose by contradiction that the lemma fails. Set $\theta_j=1/j$ for $j>32$. For each fixed $j$, there exist $R_{j,k}\to\infty$ as $k\to\infty$ and minimizers $v_{j,k}$ satisfying \eqref{cond:lemma persist} such that
\begin{equation*}
  \int_{B_1}|v_{j,k}(z+\theta_j y)-u_{Q\T}(y)|\,dy>\e\qquad\text{for all } z\in B_{1/32},\ Q\in O(3).  
\end{equation*}

By Proposition~\ref{prop:compactness}, passing to a subsequence in $k$, we have $v_{j,k}\to u_{\cp_j}$ in $L^1(B_{1/2})$ for some minimizing partition $\cp_j=(P_{j,i})_{i=1}^4$ in $B_1$. It follows that
\begin{equation}\label{contradiciton hypo persist}
    \int_{B_{1/2}}|u_{\cp_j}-u_\T|\,dx\leq\e,\qquad \int_{B_1}|u_{\cp_j}(z+\theta_j y)-u_{Q\T}(y)|\,dy\geq\e
\end{equation}
for any $z\in B_{1/32}$ and $Q\in O(3)$.

By the local persistence of quadruple junctions (see Leonardi--Maggi \cite[proof of Theorem 3.2]{LeonardiMaggi2017} and David \cite[Proposition 18.1]{david2009holder}), for $\e$ sufficiently small there exists a quadruple junction point $z_j\in B_{1/32}\cap\pa\cp_j$. Since all four phases meet at $z_j$, we can invoke the density estimate \cite[Lemma 4.5]{CLM2016} to infer that
\begin{equation}\label{density est: persist 4-junction}
    |P_{j,i}\cap B_r(z_j)|\geq c r^3,\qquad
    i=1,\ldots,4,\quad 0<r<r_0,
\end{equation}
where $c,r_0$ do not depend on $j$.

The rescaled partitions $(\cp_j-z_j)/\theta_j$ are still minimizing. By compactness, upon a possible subsequence,
\begin{equation*}
u_{\cp_j}(z_j+\theta_j\,\cdot)\xrightarrow{L^1_{loc}(\BR^3)} u_{\cp},\qquad \cp\text{ is an entire minimizing partition.} 
\end{equation*}
The density estimate \eqref{density est: persist 4-junction} implies that all four phases of $\cp$ have positive measure in every ball centered at the origin. The classification in Lemma \ref{lem:cla min par} then yields $\cp=Q\T$ for some $Q\in O(3)$, contradicting the second inequality in \eqref{contradiciton hypo persist}.
    
\end{proof}

Now we are ready to locate blowup centers for $v_R$ using Lemma \ref{lem:persist 4-junction} to establish the existence of an entire minimizing solution resembling quadruple junctions at infinity.

\begin{proposition}\label{prop:existence}
    There exists an entire minimizing solution $u\in C^2_{loc}(\BR^3;\BR^m)$ such that the rescaled function $u_R(x):=u(Rx)$ satisfies
    \begin{equation}\label{L1 conv, exist prop}
        \lim_{R\to\infty} \left(\inf_{Q\in O(3)} \|u_R-u_{Q\T}\|_{L^1(B_1)}\right)=0.
    \end{equation}
    That said, $u_{R}$ has the quadruple junction asymptotic structure at infinity. Moreover, 
    \begin{equation}\label{ene conv, exist prop}
        \lim_{R\to\infty}\Theta(u,0,R)= 6\arcsin\f{\sqrt6}{3}.
    \end{equation}
\end{proposition}

\begin{proof}
    Let $v_R\in H^1(B_2;\BR^m)$ be the maps defined at the beginning of Section \ref{sec:existence} and satisfies \eqref{cond:lemma persist}. Fix $\e$ sufficiently small (the requirement on smallness will be specified later in the proof), and let $\theta$ and $R_0$ be given by Lemma \ref{lem:persist 4-junction}. 

    Let $R\gg R_0$. Using Lemma \ref{lem:persist 4-junction}, there exist $z_1\in B_{\f1{32}},\, Q_1\in O(3)$ such that 
    \begin{equation*}
        \int_{B_1} |v_R(z_1+\theta y)-u_{Q_1\T}|\,dy\leq \e.
    \end{equation*}
    Set $v_R^1(y)=v_R(z_1+\theta y)$. $v_R^1$ minimizes the functional $J_{\theta R}(\cdot,B_1)$. Let $K$ be the largest integer such that $\theta^K R\geq R_0$. Applying Lemma \ref{lem:persist 4-junction} successively for $k=2,...,K$, we obtain a sequence of $z_k\in \BR^3$, $Q_k\in O(3)$ such that 
    \begin{align}
    \label{exist prop: all scale1}
&v_R(z_k+\theta^k y)\ \ \text{minimizes}\ \ J_{\theta^k R}(\cdot,B_1),\quad |z_k-z_{k-1}|\leq \f{\theta^{k-1}}{32},\\
\label{exist prop: all scale2}        &\qquad\qquad \int_{B_1} |v_R(z_k+\theta^k y)-u_{Q_k\T}|\,dy\leq \e.
    \end{align}
    Setting $z_0=0$, we obtain
    \begin{align}
      \label{zK} & \quad|z_K|\leq \sum_{k=1}^K |z_k-z_{k-1}|\leq \sum_{k=1}^K \f{\theta^{k-1}}{32}\leq \f{1}{31},\\
      \label{zK-zk} &|z_K-z_k|\leq \sum_{j=k+1}^K|z_j-z_{j-1}|\leq \frac{\theta^{k}}{31},\quad 1\leq k\leq K-1.
    \end{align}
    Now for any $r\in [\f{R_0}{\theta},\frac{R}{2})$, there is $j\in\{1,2,...,K\}$ such that 
    \begin{equation*}
        \theta^j R\leq r<\theta^{j-1}R.
    \end{equation*}
    Fix $\delta=\frac18\min_{i\neq j} |a_i-a_j|$. We claim that for any $i\in\{1,2,3,4\}$, $r\in  [\f{R_0}{\theta},\frac{R}{2})$,
    \begin{equation}\label{ratio ineq}
        \frac{|\{z\in B_{\f{r}{R}}(z_K): |v_R(z)-a_i|\leq \delta\}|}{|B_{\frac{r}{R}}|} >\f{\theta^3}{16},
    \end{equation}
     provided $\e$ is chosen to be suitably small. 

    To prove the claim, we first consider $r=\theta^j R$. It is straightforward to derive from \eqref{exist prop: all scale2} that 
    \begin{equation*}
       |\{z\in B_{\theta^j}(z_j):|v_R(z)-a_i|\leq \delta\}|  >\f{1}{8}|B_{\theta^j}|=\frac{1}{6}\pi\theta^{3j},\quad \forall i,
    \end{equation*}
    as long as $\e<\frac{\pi \delta}{6}$. Then by $|z_j-z_K|\leq \f{\theta^j}{31}$, we get 
    \begin{equation*}
    \begin{split}
        &|\{z\in B_{\theta^j}(z_K):|v_R(z)-a_i|\leq \delta \}| \geq |\{z_j+Q_jT_i\}\cap B_{\f{30}{31}\theta^j}(z_j)|-\f18|B_{\theta^j}| \\
        &\qquad\qquad\qquad\qquad\geq \left(\f14 (\f{30}{31})^3-\f18\right)|B_{\theta^j}|>\f1{16}|B_{\theta^j}|.
    \end{split}
    \end{equation*}
    Thus \eqref{ratio ineq} holds for $r=\theta^j R$. For general $r\in(\theta^jR,\theta^{j-1}R)$, we have 
    \begin{equation*}
       \frac{|\{z\in B_{\f{r}{R}}(z_K): |v_R(z)-a_i|\leq \delta\}|}{|B_{\frac{r}{R}}|} \geq \frac{|\{z\in B_{\theta^j}(z_K): |v_R(z)-a_i|\leq \delta\}|}{|B_{\theta^{j-1}}|}>\f{\theta^3}{16},  
    \end{equation*}
    which proves the claim.

Define $V_R(x):=v_R(z_K+\frac{x}{R})$. Then $V_R$ locally minimizes $J$ on $B_{\frac{R}{2}}$ and satisfies that $\|V_R\|_{C^{2,\alpha}(B_{R/2})}$ is uniformly bounded independently of $R$, thanks to the elliptic regularity theory. Additionally, 
\eqref{ratio ineq} becomes 
\begin{equation}\label{ratio ineq 2}
    \frac{|\{z\in B_{r}: |V_R(z)-a_i|\leq \delta\}|}{|B_{r}|} >\f{\theta^3}{16},\quad \forall i\in\{1,2,3,4\},\ r\in[\f{R_0}{\theta},\frac{R}{2}).
\end{equation}
The uniform $C^{2,\alpha}_{loc}$ estimate implies that, along a subsequence $R_n\to\infty$, $V_{R_n}$ converges in $C^2(D)$ to an entire minimizing solution $U\in C^{2,\alpha}_{loc}(\BR^3;\BR^m)$ for any compact subset $D\subset \BR^3$. $U$ inherits the minimality from $V_R$. \eqref{ratio ineq 2} also passes to $U$ and now writes
\begin{equation}\label{ratio ineq 3}
    \frac{|\{z\in B_{r}: |U(z)-a_i|\leq \delta\}|}{|B_{r}|} >\f{\theta^3}{16},\quad \forall i\in\{1,2,3,4\},\ r\geq \f{R_0}{\theta}.
\end{equation}

We claim $U$ is the solution we seek. Suppose either \eqref{L1 conv, exist prop} or \eqref{ene conv, exist prop} fails for $U$, then there exist $\eta>0$ and a sequence $R_j\to\infty$, such that for each $j$, either $\inf_{Q\in O(3)}\|U_{R_j}-u_{Q\T}\|_{L^1(B_1)}>\eta$ or $|\Theta(U,0,R_j)-6\arcsin\f{\sqrt 6}{3}|>\eta$. Passing to a subsequence, Proposition \ref{prop:compactness} implies that 
\begin{equation*}
    U_{R_j}\xrightarrow{L^1_{loc}(\BR^3)} u_\cp,\quad \Theta(U,0,R_j)\to J_0(\cp,B_1), 
\end{equation*}
for a minimizing partition $\cp$ which is classified in Lemma \ref{lem:cla min par}. It is easy to see that $\cp$ must be a quadruple junction centered at the origin in order to satisfy \eqref{ratio ineq 3}, which forces a positive definite volume fraction for each phase at every large scale. Therefore $\cp=Q\T$ for some $Q\in O(3)$. We arrive at a contradiction with the choice of $R_j$. The proof is complete.  
\end{proof}

\begin{rmk}
    For now, we allow the orthogonal transformation $Q$ in \eqref{L1 conv, exist prop} to change with respect to $R$, which means the quadruple junction may slowly rotate as $R\to\infty$. In Section \ref{sec:uniqueness} we will refine the asymptotic behavior to show that the blowdown limit is unique, and therefore does not depend on the sequence $R_i$.
\end{rmk}

\section{Uniqueness of the blowdown limit}\label{sec:uniqueness}

Let $u$ be the entire minimizing solution obtained in Proposition \ref{prop:existence} and write $u_R(x)=u(Rx)$. To complete the proof of the main theorem, we need to show that the blowdown limit $u_{Q\T}$ at infinity is unique and prove the convergence rate \eqref{main thm:conv rate}. The key step is the following result which asserts that at every large scale, $u_R$ can be well-approximated by an almost minimizing partition. 

\begin{proposition}\label{prop:appr by almost min par}
    There exist constants $C,\lambda>0$ such that, for sufficiently large $R$, there is a partition $\cp_R$ of $\BR^3$ satisfying 
    \begin{equation}\label{L1 appr large scale}
        \|u_R-u_{\cp_R}\|_{L^1(B_1)}\leq CR^{-\f14}.
    \end{equation}
    Moreover, $\cp_R$ is an almost minimizing partition in the following sense. For all $x\in \BR^3$ and every competitor partition $\mathcal Q$ which agrees with $\cp_R$ outside a compact subset of $B_1(x)$, it holds that 
    \begin{equation}\label{est:almost min par}
        J_0(\cp_R,B_1(x))\leq J_0(\mathcal{Q},B_1(x))+\lambda |\{u_{\cp_R}\neq u_{\mathcal Q}\}|.
    \end{equation}
    \end{proposition}

Before proving Proposition \eqref{prop:appr by almost min par}, we begin by identifying the junction region, two-phase interfaces and pure-phase regions of $u_R$. 

Fix a smooth non-increasing weight function $w(r)\in C^\infty([0,\infty);(0,1])$ by 
    \begin{equation*}
        w(r):=\begin{cases}
            1, &r\in[0,4],\\
            \text{smooth interpolation}, & r\in[4,6],\\
            e^{-r}, & r\in[6,\infty).
        \end{cases}
    \end{equation*}
Write $w(x)=w(|x|)$ for $x\in\BR^3$. Define the weighted Allen-Cahn energy $J^w_R$ and the weighted perimeter functional $J_0^w$ by
    \begin{align*}
        &J^w_R(v):= \int_{\BR^3} w \left(\f1{2R}|\na v|^2+RW(v)\right)\,dx, \quad v\in H^1_{loc}(\BR^3;\BR^m),\ |v|+|\na v| \text{ uniformly bounded;}\\
        &\qquad\quad J^w_0(\cp):=\int_{\BR^3} w \,d\,J_0(\cp, \cdot), \quad \cp \text{ being a locally finite perimeter partition of }\BR^3. 
    \end{align*}
Using Lemma \ref{lem:rough upper bdd}, we have 
\begin{equation} 
    J_R^w(u_R)\leq C. 
\end{equation}

Set the small constant 
    \begin{equation*}
       h:=\f{1}{\sqrt R}. 
    \end{equation*}
We will use balls of radius $h$ in the variables of $u_R$ to cover the region where more than two phases join together. Away from such ``singular balls" whose total volume and surface area can be controlled, we can identify phases $a_i$ to obtain the approximating partition $\F_R$. 

Set the singular set 
    \begin{equation*}
        \cs:=\{x:\Theta(u,Rx,Rh)\geq \frac{5\pi}{4}\}. 
    \end{equation*}

We first observe the following elementary geometric property for any entire minimizing partition $\cp$ classified in Lemma \ref{lem:cla min par}. There is a constant $C_0>0$ such that, if $\cp|_{B_r(x)}$ consists of more than two phases, then there exists a point $z\in B_{C_0r}(x)$ such that $\lim_{s\to 0}\Theta_0(\cp,z,s)\geq \frac{3\pi}{2}$, i.e. $z$ is a triple or quadruple junction point for $\cp$. Equivalently, if there is no triple junction or quadruple junction point in $B_{C_0r}(x)$, then $\cp$ is a constant or two-phase partition in $B_r(x)$, with $\Theta_0(\cp,x,r)\leq \pi$. To see this property, we just need to notice that any pair of interfaces for $\cp$ forms a fixed positive angle. Therefore if two distinct branches of interface appear in a small ball, they must join together to generate singular junctions somewhere nearby. 

    The observation above can be extended to the diffuse solution $u_R$. 
    
    \begin{lemma}\label{lem:away S}
    Fix $0<\delta\ll 1$ as in Lemma \ref{lem:uniform compactness}. For all sufficiently large $R$, if $\dist(x,\cs)>C_0h$, then there exists a map $v_x\in \mathrm{BV}(B_h(x);\{a_1,a_2,a_3,a_4\})$ such that 
    \begin{equation}\label{appr by vx}
        \f{1}{h^3} \int_{B_h(x)}|u_R-v_x|\,dy \leq \delta,
    \end{equation}
    where 
    \begin{align*}
        \text{ either }\ &v_x\equiv a_i,\\
        \text{ or }\ &v_x=a_i\1_{H}+a_j\1_{B_h(x)\setminus H}, \text{ where }H=\{y: (y-z)\cdot \nu>0\},\ z\in B_h(x),\ \nu\in\mathbb{S}^2.
    \end{align*}
    
    \end{lemma}
    
\begin{proof} Apply Lemma \ref{lem:uniform compactness} to $u$ at $Rx$, with $r=\sqrt{R}$, and $L>C_0+1$. \eqref{uniform L1 conv} identifies a minimizing partition $\mathcal Q$ and we simply assign $v_x(y)= u_{\mathcal{Q}}(R^{\f12}(y-x))$. Suppose by contradiction $v_x$ takes more than two values in $B_h(x)$, then the geometric observation above implies that there exists $z\in B_{C_0h}(x)$ such that $\Theta_0(\mathcal{Q}, R^{1/2}(z-x), s)\geq \frac{3\pi}{2}$ for every $s>0$. It follows from \eqref{uniform ene density conv} that $\Theta(u,Rz, R^{\f12})\geq \frac{3\pi}{2}-\delta>\f{5\pi}{4}$, which means $z\in \cs$, contradicting $\dist(x,\cs)>C_0h$.
\end{proof}

\begin{lemma}\label{lem:cover S}
    For all sufficiently large $R$, all $x\in \BR^3$, every $t\geq h$, $\cs\cap B_t(x)$ can be covered by at most $C(t/h)^{3/2}$ balls of radius $h$. Here the constant $C$ is independent of $R,x,t$. 
\end{lemma}

\begin{proof}
    Fix a constant $\tau\in(0,\f1{16})$, whose value will be specified later. Assume $\tau^2 t\geq h$, otherwise the conclusion is immediate. Apply Lemma \ref{lem:uniform compactness} at $Rx$ with radius $r=Rt$ and $L>\tau^{-2}$ to obtain a minimal partition $\mathcal{Q}$. Then for any $y\in \cs\cap B_t(x)$, \eqref{uniform ene density conv} and \eqref{ineq:comp density} imply
    \begin{equation*}
        \Theta_0(\mathcal{Q}, \f{y-x}{t}, \tau^2)\geq \Theta(u,Ry,R\tau^2 t)-\delta \geq  \Theta(u,Ry,R^{1/2})-2\delta>\frac{9\pi}{8}. 
    \end{equation*}
    By the geometric observation illustrated before, $\mathcal{Q}$ has a junction point of more than two phases inside $B_{C_0\tau^2}(\f{y-x}{t})$. Consider the translated and rescaled partition $\widetilde{\cq}$ on $B_{2t}(x)$ such that $u_{\widetilde{\cq}}(y)=u_{\cq}(\frac{y-x}{t})$, then the set of junction set of more than two phases for $\widetilde{\cq}$ in $B_{2t}(x)$ consists of at most four line segments, of total length $O(t)$. Consequently, it can be covered by at most $C_1\tau^{-1}$ balls of radius $\frac{\tau t}{2}$. Enlarge these balls to have radius $\tau t$. Then $\cs\cap B_t(x)$ will be covered by the enlarged balls when we choose $\tau$ suitably small such that $\f{\tau}{2}>C_0\tau^2$. Moreover, we can further require that $\f{C_1}{\tau}\leq \tau^{-3/2}$. Then we obtain at most $\tau^{-3/2}$ balls of radius $\tau t$ that cover $\cs\cap B_t(x)$. 

    Now we repeat this process: for any ball $B_{\tau t}(y_i)$ in the covering, we can further cover $B_{\tau t}(y_i)\cap \cs$ with $\tau^{-3/2}$ balls of radius $\tau^2t$, giving at most $\tau^{-3}$ balls covering $\cs\cap B_t(x)$. Stop refining the covering at the first $k$ with $\tau^{k+2} t< h$.  We arrive at $\tau^{-3k/2}$ balls of radius $\tau^k t$. For each ball, we can further cover it by a bounded number (only depending on $\tau$) of $h$-radius balls. Since $\tau^{-3k/2} \leq (t/h)^{3/2}$, the proof of Lemma \ref{lem:cover S} is complete.   
\end{proof}
\begin{rmk}
    From the proof, the power $\f32$ in the upper bound for the number of balls can be modified to any $p\in (1,2)$. Here we simply take $\f32$ as we only need the set $\mathcal{S}$ to have ``dimension" less than 2 when observing at the scale $h$. 
\end{rmk}

Based on the covering constructed in Lemma \eqref{lem:cover S}, we construct the following set $E$ covering the $C_0h$ neighborhood of $\cs$.  By Lemma \ref{lem:cover S}, there exists a $h/2$-separated family $\{x_k\}\subset \cs$, ordered by increasing distance to the origin, such that for every $t>h$, 
\begin{equation*}
    \mathcal{S}\cap B_t\subset \bigcup_{k=1}^{K(t)}\overline{B}_h(x_k),\  \text{ for }K(t)\leq C(t/h)^{3/2}. 
\end{equation*}
Define the set 
\begin{equation*}
    E:=\bigcup_{k=1}^{\infty}\overline{B}_{(C_0+1)h}(x_k),
\end{equation*}
then 
\begin{equation*}
    \{x: \dist(x,\cs)\leq C_0h\}\subset E.
\end{equation*}
We have 
\begin{equation}\label{int w E}
   \int_E w(x)\,dx \leq \sum_{n=0}^\infty\int_{E\cap (B_{n+1}\setminus B_n)}w(x)\,dx\\
   \leq C\sum_{n=0}^\infty e^{-n} \left(\f{n+1}{h}\right)^{3/2} h^3\leq Ch^{3/2};
\end{equation}
\begin{equation}\label{int w paE}
    \int_{\pa E} w(x)\,d\ch \leq \sum_{n=0}^\infty\int_{\pa E\cap (\overline{B}_{n+1}\setminus B_n)}w(x)\,d\ch\\
    \leq C\sum_{n=0}^\infty e^{-n} \left(\f{n+1}{h}\right)^{3/2} h^2\leq Ch^{1/2}.
\end{equation}

For each $i\in\{1,2,3,4\}$, let $A_i$ be the set of points $y\in\BR^3$ where $a_i$ is the nearest well to $u_R(y)$ in Euclidean distance. For the point with equal smallest distance to several wells, choose the smallest index for that point. In this way, we have $\BR^3=\bigcup_{i=1}^4A_i$ and $A_i\cap A_j=\emptyset$ for any $i\neq j$. Set 
\begin{align*}
    &\qquad \qquad f_i(x):=\frac{|A_i\cap B_h(x)|}{|B_h|},\quad\text{for }i\in \{1,2,3,4\},\\
    & \Omega_{ij}:=\{x\notin E: f_i(x)>\f14,\,f_j(x)>\f14\}, \ \forall i<j,\quad \Omega:=\bigcup_{i<j}\Om_{ij}.
\end{align*}
From the definition it is easy to see that  $f_i(x)$ is continuous. Another not so obvious observation is that $\Om_{ij}$ are disjoint sets. Indeed, suppose $x\in \Om_{ij}\cap\Om_{kl}$ for $\{i,j\}\neq\{k,l\}$. Then it follows from Lemma \ref{lem:away S} that $u_R$ can be approximated by a constant or two-phase map $v_x$ in $B_h(x)$. In particular, there is an index $\kappa \in\{i,j,k,l\}$ such that $a_\kappa$ does not appear in the map $v_x$. Then we have 
\begin{equation*}
    \f{1}{h^3}\int_{B_h(x)} |u_R-v_x| \,dy\geq \f18 \min_{i\neq j}|a_i-a_j|\cdot \f{|B_h|}{h^3}=\f{\pi}{6} \min_{i\neq j}|a_i-a_j|.
\end{equation*}
Taking $\delta<\f{\pi}{12} \min_{i\neq j}|a_i-a_j|$ in Lemma \ref{lem:away S} yields a contradiction. 

Furthermore, for any $x\in \Om_{ij}$, the approximating two-phase map $v_x$ in $B_h(x)$ satisfies 
\begin{equation}\label{Om ij two phase}
    \min\{|B_h(x)\cap \{v_x=a_i\}|, |B_h(x)\cap \{v_x=a_j\}|  \} >\f{|B_h|}{5}.
\end{equation}
The argument is the same as for the disjointness of $\Om_{ij}$. Suppose \eqref{Om ij two phase} does not hold, say $|B_h(x)\cap \{v_x=a_i\}|\leq \frac{|B_h|}{5}$, then the set $A_i\cap B_h(x)\cap \{v_x=a_j\}$ has measure greater than $\f{|B_h|}{20}$, which again contradicts the conclusion of Lemma \ref{lem:away S} when choosing $\delta$ suitably small.

Based on $u_R$, we have so far defined the junction region $E$ as well as the two-phase interfacial region $\Om$. The next lemma asserts that outside $E$ and $\Omega$, we can identify a unique phase for every point.

\begin{lemma}\label{lem:phase out of E,Om}
    For every $x\notin E\cup \Om$, there exists a unique $i\in\{1,2,3,4\}$ such that $f_i(x)\geq \f23$,
    and 
    \begin{equation}\label{exp close}
        |u_R(x)-a_i|\leq Ce^{-cR^{\f12}},
    \end{equation}
    for constants $C,c$ independent of $R$.
\end{lemma}

\begin{proof}
    Fix $\delta$ as in Lemma \ref{lem:away S} sufficiently small and take $x\notin E\cup \Om $. The total fraction corresponding to wells absent from $v_x$ is at most $C\delta$ thanks to \eqref{appr by vx}. If $v_x$ has only one phase $a_i$, then $f_i(x)\geq 1-C\delta\geq \f23$. If $v_x$ has two wells $a_i$, $a_j$, suppose $f_i(x)>f_j(x)$, then we have 
    \begin{equation*}
        f_i(x)=1-f_j(x)-\sum_{k\notin \{i,j\}}f_k(x)\geq \f34-C\delta\geq \f23. 
    \end{equation*}
    Thus we can identify a unique $i$ such that $f_i(x)\geq \f23$. Denote by $l$ the plane that separates the two phases of $v_x$ in $B_h(x)$ ($l$ is empty when $v_x\equiv a_i$). We claim that $\dist(x,l)>\f{h}{5}$. Otherwise, 
    \begin{equation*}
       \f{\{v_x=a_j\}\cap B_h(x)}{|B_h|} \geq \f12-\f{\f15\pi}{\f43\pi}=\f{7}{20}>\f14+C\delta, 
    \end{equation*}
    which contradicts $f_j(x)\leq \f14$ and \eqref{appr by vx}. Here $a_j$ is the other well of $v_x$ occupying a smaller portion in $B_h(x)$. Consequently, we have $v_x=a_i$ on $B_{h/5}(x)$. 

    By Hypothesis $(\mathrm{H}_1)$, there exists a constant $\eta=\eta(W)$ such that 
    \begin{equation*}
        \eta<\f14\min_{i<j}|a_i-a_j|,\quad c_1I\leq D^2W(z)\leq c_2I,\ \ \forall z\in B_\eta(a_i), 
    \end{equation*}
    for some $c_2>c_1>0$. If $|u_R(y)-a_i|\geq \eta$ for some $y\in B_{h/10}(x)$, then $|u(z)-a_i|\geq \f{\eta}{2}$ for any $z\in B_{r_\eta}(Ry)$ due to the uniform boundedness of $|\na u|$. This further implies 
    \begin{equation*}
        |B_1(Ry)\cap \{|u-a_i|>\f{\eta}{2}\}|\geq c_\eta>0.
    \end{equation*}
    Then we invoke the vector-valued density estimate by Alikakos-Fusco \cite[Theorem A]{AFDensity} to obtain that 
    \begin{equation}
        \f{1}{h^3}\int_{B_{h/10}(y)} |u_R-a_i|\,dx= \f{1}{(Rh)^3} \int_{B_{Rh/10}(Ry)}|u-a_i|\,dx\geq C(\eta,W,M_0)>0, 
    \end{equation}
    a contradiction to \eqref{appr by vx} when $\delta$ is chosen sufficiently small. Hence, 
    \begin{equation*}
        |u_R(y)-a_i|\leq \eta, \quad\text{for any }\, y\in B_{h/10}(x).
    \end{equation*}
    The exponential closeness estimate \eqref{exp close} then follows by an elliptic comparison argument, see for example \cite[Lemma 4.5]{afs-book}.   
\end{proof}

\begin{lemma}\label{lem:size Om}
There are constants $C_1,C_2>0$, independent of $R$, such that 
\begin{equation}\label{ene Bh Om}
    J_R(u_R;B_h(x))\geq C_1h^2,\qquad\text{for any }x\in \Om,
\end{equation}
\begin{equation}\label{int w Om}
    \int_{\Om} w(x)\,dx\leq C_2h.
\end{equation}
\end{lemma}
\begin{proof}
 Take $x\in \Om_{ij}$. Set the function $d_i(x)=\min\{d_W(x,a_i),1\}$. By \eqref{BV norm eR},
 \begin{equation*}
     d_i(a_i)=0,\quad d_i(a_j)=1,\quad e_R(u_R)\geq |\na d_i(u_R)|.
 \end{equation*}
 Utilizing \eqref{appr by vx}, \eqref{Om ij two phase}, and Poincar\'{e} inequality, we have 
 \begin{align*}
     J_R(u_R,B_h(x))&\geq \int_{B_h(x)}|\na d_i(u_R)|\,dy\\
     &\geq \f{C}{h}\int_{B_h(x)} \bigg|d_i(u_R(y))-\fint_{B_h(x)}d_i(u_R)\bigg|\,dy\\
     &\geq \f{C}{h}\left(\int_{B_h(x)}\bigg|d_i(v_x(y))-\fint_{B_h(x)}d_i(u_R)\bigg|\,dy-C\delta h^3\right) \\
     &\geq \f{C}{h} \left(\f{|B_h|}{5}-C\delta h^3\right)\geq C_1h^2,\qquad \text{for some }C_1>0,
     \end{align*}
which proves \eqref{ene Bh Om}. Now rewrite \eqref{ene Bh Om} as
\begin{equation*}
    \int_{B_h(x)}e_R(u_R(y))\,dy\geq C_1h^2.
\end{equation*}
Multiplying this by $w(x)$ and integrating over $\Om$ implies 
\begin{align*}
    C_1h^2\int_\Om w(x)\,dx&\leq \int_{\{\dist(y,\Om)\leq h\}} e_R(u_R(y)) \left(\int_{\Om\cap B_h(y)} w(x)\,dx\right)\,dy\\
    &\leq Ch^3 \int_{\BR^3} e_R(u_R(y))w(y)\,dy\leq Ch^3, 
\end{align*}
where we used the fact that $w(x)\leq Cw(y)$ when $x\in B_h(y)$. Dividing by $h^2$ gives \eqref{int w Om}.
\end{proof}

\begin{proof}[Proof of Proposition \ref{prop:appr by almost min par}]
    
For a constant $K>0$ which will be determined later, we consider the following minimization problem: seek a four-partition $\cp=\{P_1,P_2,P_3,P_4\}$ of $\BR^3$ that minimizes the functional
\begin{equation}\label{def:pen func}
    \mathfrak{J}_R(\cp):= J_0^w(\cp)+K\int_{\BR^3} w(|x|) |u_R(x)-u_{\cp}(x)|\,dx.
\end{equation}

Local BV compactness and lower semicontinuity imply the existence of a minimizer by the direct method in calculus of variations. We denote a minimizer of \eqref{def:pen func} by $\cp_R$. In the rest of the proof, we proceed in three steps to show that the minimizer $\cp_R$ satisfies both \eqref{L1 appr large scale} and \eqref{est:almost min par}, provided $K$ is suitably chosen.

\begin{step}
$\cp_R$ is an almost minimizing partition. Let $\mathcal{Q}$ agree with $\cp_R$ outside a compact subset of $B_1(x)$. Denote $\{x: u_{\cp_R}\neq u_{\mathcal Q}\}$ by $D$. For any $t>0$, define the set 
\begin{equation*}
    A_t:=\{y\in\BR^3: w(|y|)<\f{1}{t}\}. 
\end{equation*}
Then we have for any $z\in \BR^3$, 
\begin{equation}\label{int 1 At}
    \int_0^\infty w(|z|)\1_{A_t}(z)\,dt=1.
\end{equation}
Consider the partition $\mathcal Q_t$ defined by
\begin{equation*}
   u_{\mathcal Q_t}(y):= \begin{cases}
        u_{\mathcal Q}(y), & y\in A_t,\\
        u_{\cp_R}(y), & y\notin A_t.
    \end{cases}
\end{equation*}
Then $\mathcal Q_t$ differs from $\cp_R$ only on $\overline{D\cap A_t}$. For a.e. $t>0$, the additional interface created by gluing lies on $\{w=\f1t\}$ where $u_\cq$ and $u_{\cp_R}$ differ, hence in $D\cap \{w=\f1t\}$ up to an $\ch$-null set. Comparing  $\mathfrak J_R$ for $\mathcal{Q}_t$ and $\cp_R$ leads to 
\begin{equation}\label{ineq:comp At}
    \int_{B_1(x)\cap A_t} w(|y|)(d\, J_0(\mathcal P_R)-d\,J_0(\mathcal Q))\leq K\max_{i,j}|a_i-a_j|\int_{D\cap A_t} w\,dy+\int_{D\cap \{w=\f{1}{t}\}} w\,d\mathcal H^2.
\end{equation}
Integrating this inequality for $t$ on $[0,\infty)$, the left-hand side integrates to $J_0(\cp_R,B_1(x))-J_0(\mathcal Q,B_1(x))$ thanks to the identity \eqref{int 1 At}. Similarly, the first term on the right-hand side integrates to $K\max_{i,j}|a_i-a_j||D|$. For the second term on the right-hand side, using the coarea formula we derive that 
\begin{equation*}
   \int_0^\infty dt \int_{D\cap \{\f{1}{w}=t\}} w\,d\ch=\int_D w|\na(\f1{w})|\,dy=\int_D |\na \ln (w(|y|))|\,dy\leq \|\na \ln(w)\|_{L^\infty(\BR^3)}|D|.
\end{equation*}
Therefore, 
\begin{equation}\label{ineq:comp At 2}
    J_0(\cp_R,B_1(x))\leq J_0(\mathcal Q,B_1(x))+ \lambda |D|,\quad \text{ for } \lambda=K\max_{i,j}|a_i-a_j|+ \|\na \ln(w)\|_{L^\infty(\BR^3)}.
\end{equation}
This verifies \eqref{est:almost min par} and consequently $\cp_R$ is an almost minimizing partition.
\end{step}

\begin{step}
    We construct a partition $\mathcal F_R$ from $u_R$, which provides an upper bound for $\mathfrak J_R(\cp_R)$. 

    Recall that in the proof of Lemma \ref{lem:size Om}, we have defined $d_i(z)=\min\{d_W(z,a_i),1\}$. For any $i<j$, apply coarea formula to $d_i(u_R(x))$ on $\Om_{ij}$. We have 
    \begin{align*}
   \int_h^{1-h}\left( \int_{\Om_{ij}\cap \{d_i(u_R)=t\}} w(x)\,d\ch \right)\,dt \leq \int_{\Om_{ij}}w|\na (d_i(u_R))|\,dx\leq \int_{\Om_{ij}}w(x) e_R(u_R(x))\,dx.    
    \end{align*}
    Therefore, there exists $t_{ij}\in (h,1-h)$ such that 
    \begin{equation}\label{int w interface Omij}
        \int_{\Om_{ij}\cap \{d_i(u_R)=t_{ij}\}}w(x)\,d\ch\leq \f{1}{1-2h} \int_{\Om_{ij}}w(x)e_R(u_R(x))\,dx.
    \end{equation}
    Define the partition $\F_R$ by
    \begin{equation*}
        u_{\F_R}(x)=\begin{cases}
            a_1, & x\in E,\\
            a_i, & x\in\Om_{ij},\ d_i(u_R(x))\leq t_{ij},\\
            a_j, & x\in\Om_{ij},\ d_i(u_R(x))>t_{ij},\\
            a_i, & x\notin E\cup\Om,\ f_i(x)\geq \f23.
        \end{cases}
    \end{equation*}
    Note that the interface of $\F_R$ could intersect with $\pa E$, $\Om_{ij}\cap \{d_{i}(u_R)=t_{ij}\}$ and $\pa \Om\setminus \pa E$. We next exclude the possibility of the third case. Take $x\in \pa\Om_{ij}\setminus \pa E$, and assume without loss of generality that $f_i(x)\geq \f23$, $f_j(x)=\f14$, and $\sum_{k\notin \{i,j\}} f_k(x)<C\delta$. By Lemma \ref{lem:phase out of E,Om} we have $|u_R(x)-a_i|\leq Ce^{-cR^{1/2}}$. For sufficiently large $R$, $Ce^{-cR^{1/2}}\ll R^{-1/2}$, which together with the continuity of $d_i(u_R(x))$ implies that $u_{\F_R}\equiv a_i$ in a neighborhood $B_s(x)$. Thus $\pa\Om\setminus \pa E$ does not contribute to the interface of $\F_R$.

    Since $\Om_{ij}$ are disjoint, \eqref{int w paE} and \eqref{int w interface Omij} imply
    \begin{equation}\label{est J0w FR}
    \begin{split}
        &J^w_0(\F_R)\leq \sum_{i<j}\int_{\Om_{ij}\cap\{d_i(u_R(x))=t_{ij}\}} w\,d\ch +\int_{\pa E}w\,d\ch\\
        &\qquad \leq \f{1}{1-2h} J_R^w(u_R)+Ch^{1/2}\leq J_R^w(u_R)+CR^{-1/4}.
        \end{split}
        \end{equation}
    Moreover, it follows from \eqref{int w E}, \eqref{int w Om} and \eqref{exp close} that 
    \begin{equation}
        \label{est uFR to uR}
        \int_{\BR^3} w|u_R-u_{\F_R}|\,dx\leq Ch^{3/2}+C_2h+ Ce^{-cR^{1/2}} \int_{\BR^3} w\,dx\leq CR^{-1/2}.
    \end{equation}
    We obtain the following upper bound for $\mathfrak J_R(\cp_R)$:
    \begin{equation}
        \label{compare ene cpr, fr}
        \mathfrak J_R(\cp_R)\leq \mathfrak J_R(\F_R)\leq J_R^w(u_R)+CR^{-1/4}+CKR^{-1/2}.
    \end{equation}
\end{step}

\begin{step}
Combining \eqref{compare ene cpr, fr} and the definition of $\mathfrak J_R$ \eqref{def:pen func} gives 
\begin{equation}\label{est L1 close ur upr 1}
    K\int_{\BR^3} w|u_R-u_{\cp_R}|\,dx\leq J_R^w(u_R)-J_0^w(\cp_R)+CR^{-1/4}+CKR^{-1/2}.
\end{equation}
In order to establish \eqref{L1 appr large scale}, it remains to control $J_R^w(u_R)$ by $J_0^w(\cp_R)$ plus some small remainder terms. We will prove the following lemma after completing the proof of Proposition \ref{prop:appr by almost min par}.
\begin{lemma}\label{lem:recovery of PR}
    Let $\cp_R$ be a minimizer of \eqref{def:pen func} satisfying \eqref{est:almost min par}, with fixed and sufficiently large $K$. There exist constants $C_3$ and $C_K$, with $C_3$ independent of $K,R$ and $C_K$ independent of $R$, such that 
    \begin{equation}\label{ene ur controlled by Pr}
        J_R^w(u_R)\leq J_0^w(\cp_R)+C_3 \int_{\BR^3} w|u_R-u_{\cp_R}|\,dx+C_KR^{-1/4}.
    \end{equation}
\end{lemma}
We first assume Lemma \ref{lem:recovery of PR} and prove \eqref{L1 appr large scale}. Combining \eqref{est L1 close ur upr 1} and \eqref{ene ur controlled by Pr} we get 
\begin{equation}\label{weighted ur pr}
    K\int_{\BR^3} w|u_R-u_{\cp_R}|\,dx\leq C_3 \int_{\BR^3} w|u_R-u_{\cp_R}|\,dx+C_K R^{-1/4},
\end{equation}
where the $R^{-1/2}$ term is absorbed by the $R^{-1/4}$ term. Taking $K$ sufficiently large with $K>C_3+1$ gives
\begin{equation}\label{weighted ur pr 2}
    \int_{\BR^3} w|u_R-u_{\cp_R}|\,dx\leq CR^{-1/4},
\end{equation}
which immediately implies \eqref{L1 appr large scale} since $w\equiv 1$ on $B_1$. The proof of Proposition \ref{prop:appr by almost min par} is completed.
\end{step}
\end{proof}

\begin{proof}[Proof of Lemma \ref{lem:recovery of PR}]  The proof proceeds in two steps. We first construct a recovery map $v_R\in H^1_{loc}(\BR^3,\BR^m)$ based on the sharp partition $\cp_R$, and then derive \eqref{ene ur controlled by Pr} by comparing energies of $u_R$ and $v_R$. 

\setcounter{step}{0}

\begin{step}
The goal is to construct $v_R$ such that $|v_R|+\f{|\na v_R|}{R}\leq M_1$ independent of $R$ and $K$, and the following holds
\begin{align}
    \label{ene close vr cpr}&J_R^w(v_R)\leq J_0^w(\cp_R)+C_KR^{-1/4},\\
    \label{L1 close vr cpr}& \int_{\BR^3} w|v_R-u_{\cp_R}|\,dx\leq C_KR^{-5/6}.
\end{align}

Set 
$$
\cp_R=(P_{i}^R)_{i=1}^4,\qquad \Gamma_R= \overline{\bigcup_{i<j}\left(\pa^* P_i^R\cap \pa^* P_j^R\right)}.
$$
\eqref{est L1 close ur upr 1} implies that when $R$ is sufficiently large, $K\int_{\BR^3}w|u_R-u_{\cp_R}|\,dx\leq C$ for a constant $C$ independent of $K$. Thus we infer that $\cp_R$ can be closely approximated by a quadruple junction $Q\T$ when $K$ is suitably large, thanks to Proposition \ref{prop:existence}. In particular, all four phases have positive measure for $K,R$ sufficiently large. 

For $r>0$ sufficiently small, define the following set which roughly represents the $r$-neighborhood of the junction region of at least three phases for $\cp_R$.  
\begin{equation*}
    E_r:=\{x\in\BR^3:\,|B_r(x)\cap P_i^R|>0 \text{ for at lease three phases}\}.
\end{equation*}
We claim that 
\begin{equation}\label{int w Er}
    \int_{E_r} w(x)\,dx\leq C_Kr^{3/2}.
\end{equation}

For any $x\in \BR^3$, \eqref{est:almost min par} implies that the rescaled partition $\tilde{\cp}_R=\frac{\cp_R-x}{t}$ is almost minimizing in the sense that 
\begin{equation*}
   J_0(\tilde{\cp}_R, B_s)\leq J_0(\mathcal Q,B_s)+t\lambda| u_{\tilde{\cp}_R}\neq u_{\mathcal Q}|, \quad \forall s<\f{1}{t}, 
\end{equation*}
where $\mathcal{Q}$ is a perturbative partition of $\tilde{\cp}_R$ in $B_s$. When $t\to 0$, $t\lambda\to 0$ and $\f1t\to \infty$. Compactness of almost minimal sets (cf. \cite[Proposition 7.31]{david2009holder} and \cite[Section 4.3]{CLM2016}) implies that for any $\delta>0$, there exists a $t(\delta,K)$ such that for every $x$ and every $0<t<t_0$, there is an entire minimizing partition $\cq$ satisfying 
\begin{equation}\label{tangent partition}
    |\{u_{\f{\cp_R-x}{t}}\neq u_{\cq}\}\cap B_2|<\delta.
\end{equation}

Fix the constant $\tau$ as in Lemma \ref{lem:cover S}. Also fix $\delta=\delta(\tau)$ (with the dependence specified later) and $t=t(\delta)$ such that \eqref{tangent partition} holds for every $x$ and the associated $\mathcal Q$. Take an arbitrary $x\in \BR^3$. For $y\in E_r\cap B_t(x)$ and $r\leq \frac{\tau^2 t}{8}$, since $\cp_R$ is almost minimizing and $B_{\f{\tau^2t}{2}}(y)$ meets at least three phases with positive measure, we use the density estimate in \cite[Lemma 4.5]{CLM2016} to obtain
\begin{equation}\label{local 3 phase}
    |P^R_i\cap B_{\tau^2 t}(y)|\geq c_0(\tau^2t)^3, \quad \text{ for at least three indices }i, 
\end{equation}
where $c_0$ is a universal positive constant. Now we can specify the relation between $\delta$ and $\tau$ by setting $\delta=\f14c_0\tau^6$. Combining \eqref{tangent partition} and \eqref{local 3 phase} implies $B_{\tau^2t}(y)$ intersects at least three phase regions of $x+t\cq$. By the geometric observation ahead of Lemma \ref{lem:away S}, $y$ lies within $C_0\tau^2t$ neighborhood of the junction set for $x+t\cq$. Then we can argue as in Lemma \ref{lem:cover S} to see that $E_r\cap B_t(x)$ can be covered by at most $C(t/r)^{3/2}$ balls of radius $r$. Finally we cover the whole space by balls of radius $t$, denoted by $B_t(x_k)$, such that $|x_k-x_j|\geq t$ for any $k\neq j$. Using the exponential decay of $w(x)$, we obtain
\begin{equation*}
    \int_{E_r}w(x)\,dx\leq \sum_k\int_{E_r\cap B_t(x_k)}w(x)\,dx= \sum_{n=0}^\infty \sum_{n-1\leq |x_k|< n} \int_{E_r\cap B_t(x_k)}w(x)\,dx\leq C_Kr^{3/2}, 
\end{equation*}
which proves \eqref{int w Er}. Here we notice that the dependence of $C_K$ on $K$ comes from the dependence of $t$ on $\lambda(K)$. 

From now on we set $$r=2R^{-5/6}.$$ For any $i\neq j$, define 
\begin{equation*}
    \tilde{U}_{ij}(s)=\begin{cases}
    U_{ij}(Rs), &|s|\leq \f{r}{2}-R^{-1},\\
    a_i, &s<-\f{r}{2},\\
    a_j, &s>\f{r}{2},\\
    \text{linear interpolation}, &\f{r}{2}-R^{-1} <|s|\leq \f{r}{2}. 
    \end{cases}
\end{equation*}
By the exponential closeness of $U_{ij}$ to $a_i$ ($a_j$) at infinity, it holds that 
\begin{equation}\label{tilde Uij}
    \int_{-\f{r}{2}}^{\f{r}{2}} \left(\f1{2R}|\tilde{U}_{ij}'|^2+RW(\tilde{U}_{ij})\right)\,ds\leq 1+Ce^{-cR^{1/6}},\qquad |\tilde{U}_{ij}|+\f1{R}|\tilde{U}_{ij}'|\leq C.
\end{equation}

For $x\notin E_r$, set $v_R(x)=u_{\cp_R}(x)$ when $\dist(x,\G_R)\geq \f{r}{2}=R^{-5/6}$. Otherwise when $\dist(x,\G_R)<\f{r}{2}$, $B_r(x)$ only intersects two phases of $u_{\cp_R}$, say $a_{i}$ and $a_{j}$. We set 
\begin{equation*}
    v_R(x)=\tilde U_{ij}( s(x)),\quad \forall x\notin E_r, \ \dist(x,\G_R)<\frac{r}{2},
\end{equation*}
where $s(y)$ is the signed distance to $\G_R$ such that $|s|=\dist(y,\G_R)$, $s<0$ in $P_{i}^R$ and $s>0$ in $P_j^R$. Note that $v_R$ is continuous across $\dist(x,\G_R)=\f{r}{2}$ thanks to the definition of $\tilde{U_{ij}}$. Additionally, $v_R$ is $CR$-Lipschitz continuous on $\BR^3\setminus E_r$. Indeed, if $|x-y|<\frac{r}{2}$, then $B_{r/2}(y)\subset B_r(x)$, which means the same profile $\tilde{U}_{ij}$ of the signed distance function applies at $x$ and $y$. \eqref{tilde Uij} gives $|v_R(x)-v_R(y)|\leq CR|x-y|$. When $|x-y|>\f{r}{2}$, then the $CR$-Lipschitz condition is trivial since $Rr\gg 1$.

Utilizing the Kirszbraun's theorem on the extension of Lipschitz maps, we extend $v_R$ to $\BR^3$ such that 
\begin{equation*}
    |v_R(x)|+\f1R|\na v_R|\leq C,
\end{equation*}
where $C$ does not depend on $K,R$. \eqref{int w Er} implies
\begin{equation}\label{ene vR Er}
    \int_{E_r} w\cdot e_R(v_R)\,dx\leq C_K R^{-1/4},\qquad \int_{ E_r}w|v_R-u_{\cp_R}|\,dx \leq C_KR^{-5/4}.
\end{equation}

It remains to compute the energy of $v_R$ outside $E_r$. For $x\notin E_r$ with $\dist(x,\G_R)<\f{r}{2}$, let $p(x)\in\G_R$ be the nearest point projection of $x$ to $\G_R$. It follows that $p(x)$ lies on the regular part of $\G_R$, i.e. interface of two phases, since $B_r(x)$ contains only two phases, say $a_i$ and $a_j$. 

On any regular $a_i$-$a_j$ interface patch, let $\nu:\G_R\to \mathbb{S}^2$ be the unit normal vector pointing from $P_i^R$ to $P_j^R$ and define the scalar mean curvature $H=-\di_{\G_R}(\nu)$. For any local perturbation $X\in C_c^\infty(\BR^3;\BR^3)$ supported in a neighborhood intersecting with $\G_R$ only in this patch, set $\Phi(t)=x+tX(x)$ as a local domain variation. Compute the first variation of \eqref{def:pen func}:
\begin{align*}
    0=&\f{d}{dt}\bigg|_{t=0} \mathfrak J_R(\Phi_t(\cp_R))\\
    =&\int_{\G_R} \left[(w\di_{\G_R}X+\na w\cdot X)+Kw(|u_R-a_i|-|u_R-a_j|)(X\cdot\nu)\right]\,d\ch\\
    =&\int_{\G_R} \left[(-wH+\na w\cdot \nu)+ Kw(|u_R-a_i|-|u_R-a_j|)\right](X\cdot \nu)\,d\ch,
\end{align*}
where we have used the surface divergence theorem. Thus the Euler-Lagrange equation for $\mathfrak{J}_R$ is 
\begin{equation}\label{mc eq}
    -H+\f{\na w\cdot \nu}{w}+K(|u_R-a_i|-|u_R-a_j|)=0,
\end{equation}
on the regular $a_i$-$a_j$ interface. We have 
\begin{equation*}
    |H|\leq K\max_{i<j}|a_i-a_j| +\|\na \ln(w)\|_{L^\infty}=\lambda,
\end{equation*}
for $\lambda$ as in \eqref{ineq:comp At 2}. Furthermore, the regular interface $\pa^*P_i^R\cap\pa^* P_j^R$ is locally $C^{2,\alpha}$ by applying standard elliptic regularity to \eqref{mc eq}. 

For $x\notin E_r$ with $\dist(x,\G_R)<\f{r}{2}$, $x=F(p(x),s(x)):=p(x)+s(x)\nu(p(x))$, where $|s|=\dist(x,\Gamma_R)$. Since $p$ minimizes the distance to $x$ to $\G_R$, we have
$$
\nabla^2_{\G_R}(\f12|x-q|^2)\big|_{q=p}=I+sD_{\G_R}\nu(p)\geq 0.
$$
Then the Jacobian for the map $F(p,s)$ satisfies
\begin{equation*}
  JF(p,s)
=\det(I+sD_{\G_R}\nu(p))\leq\left(\f{\mathrm{tr}(I+sD_{\G_R}\nu(p))}{2}\right)^2=\left(1-\frac{sH(p)}2\right)^2
\le 1+C_Kr.  
\end{equation*}
Note that $e_R(v_R(x))\equiv 0$ for $x\in \{x\notin E_r,\, \dist(x,\G_R)>\f{r}{2}\}$. For $p\in \G_{ij}=\pa^*P_i^R\cap\pa^*P_j^R$, set 
\begin{equation*}
    I_{ij}(p):=\{s\in(-\f{r}2,\f{r}2): F(p,s)\notin E_r,\ p \text{ is the unique nearest point on $\G_R$ to $F(p,s)$}\}.
\end{equation*}
Since the nearest point is unique almost everywhere, we can apply the area formula to compute
\begin{equation}\label{int vr outside Er1}
\begin{split}
    &\int_{\BR^3\setminus E_r} w(x)e_R(v_R(x))\,dx\\
    = &\sum_{i<j} \int_{\G_{ij}}  \int_{I_{ij}(p)} w(p+s\nu(p)) \left(\f{1}{2R}|\tilde{U}_{ij}'(s)|^2+RW(\tilde{U}_{ij}(s))\right) JF(p,s)\,ds\,d\ch\\
    \leq & (1+C_KR^{-5/6}) (1+Ce^{-cR^{1/6}})J_0^w(\cp_R)\\
    \leq& J_0^w(\cp_R)+C_KR^{-5/6},
\end{split}
\end{equation}
where we used $w(p+s\nu(p))\leq e^{CR^{-5/6}}w(p)$ and \eqref{tilde Uij}. Similarly, we have 
\begin{equation}\label{int vr outside Er 2}
\begin{split}
     &\int_{\BR^3\setminus E_r} w(x)|v_R-u_{\cp_R}|\,dx\\
    \leq  &C\, \sum_{i<j} \int_{\pa^* P_i^R\cap\pa^* P_j^R}  \int_{I_{ij}(p)} w(p+s\nu(p))JF(p,s)\,ds\,d\ch\\
    \leq &Cr=CR^{-5/6}.
\end{split}
\end{equation}
Combining \eqref{ene vR Er}, \eqref{int vr outside Er1} and \eqref{int vr outside Er 2} yields \eqref{ene close vr cpr} and \eqref{L1 close vr cpr}. 
\end{step}

\begin{step}
    For $t>0$, define the compactly supported radial function
    \begin{equation*}
        \psi_t(x)=\psi_t(|x|)=\begin{cases}
            1, &w(|x|)\geq t,\\
            R-(R-1)\f{t}{w(x)}, & t(1-\f1R)< w(|x|)< t,\\
            0, &w(|x|)\leq t(1-\f1R).
        \end{cases}
    \end{equation*}
    $\nabla \psi_t$ is supported on the annulus $\{t(1-\f1R)< w(|x|)< t\}$, and satisfies $|\na\psi_t|\leq CR\f{|\na w|}{w}\leq CR$.
    Take $U_t(x):=\psi_t(x) v_R(x)+(1-\psi_t(x))u_R(x)$ as a competitor for $u_R$. We have 
    \begin{equation}\label{comp ur vr 1}
        \begin{split}
            &\int_{\{w(|x|)> t(1-\f1R)\} }e_R(u_R)\,dx\leq \int_{\{w(|x|)> t(1-\f1R)\}} e_R(U_t)\,dx\\
           &\qquad = \int_{\{w(x)\geq t\}} e_R(v_R)\,dx +\int_{\{ t(1-\f1R)< w(|x|)< t\}} e_R(\psi_t(x) v_R(x)+(1-\psi_t(x))u_R(x))\,dx
        \end{split}
    \end{equation}
    On the annulus $\{t(1-\f1R)< w(|x|)< t\}=\{0<\psi_t <1\}$, we have 
    \begin{align*}
        &|\na U_t|^2=|\psi_t \nabla v_R+(1-\psi_t)\nabla u_R+\nabla \psi_t\otimes(v_R-u_R)|^2\\
        &\qquad\leq \psi_t |\na v_R|^2+(1-\psi_t)|\na u_R|^2+ C|\na \psi_t||u_R-v_R|\max\{|\na u_R|,|\na v_R|\}+|\na \psi_t|^2|u_R-v_R|^2\\
        &\qquad \leq \psi_t |\na v_R|^2+(1-\psi_t)|\na u_R|^2 +CR^2|u_R-v_R|,
    \end{align*}
    for some constant $C$ independent of $R,K$. Here we used $\max\{|\nabla v_R|,|\na u_R|,|\na \psi_t|\}\leq CR$ and $\max\{|v_R|,|u_R|\}\leq C$. By the $C^2$ regularity of $W$ on bounded sets, we have 
    \begin{align*}
        W(U_t)\leq (1-\psi_t)W(u_R)+\psi_tW(v_R)+C|u_R-v_R|.
    \end{align*}
    Therefore, \eqref{comp ur vr 1} reduces to
    \begin{equation}
        \label{comp ur vr 2}
 \int_{\{\psi_t>0\}} \psi_t (e_R(u_R)-e_R(v_R))\,dx\leq \int_{\{0<\psi_t <1\}} CR|u_R-v_R|\,dx.
    \end{equation}
    For fixed $x$, 
    \begin{equation*}
        \int_0^\infty \psi_t (x)\,dt= (1+\f{1}{2(R-1)})w(x)\qquad \int_0^\infty \1_{\{\psi_t\in (0,1)\}}\,dt= \f{w(x)}{R-1}.
    \end{equation*}
    Consequently, integrating \eqref{comp ur vr 2} for $t\in(0,\infty)$ yields
    \begin{equation}\label{comp ur vr 3}
        J_R^w(u_R)\leq J_R^w(v_R)+C\int_{\BR^3 }w|u_R-v_R|\,dx.
    \end{equation}
    This, together with \eqref{ene close vr cpr} and \eqref{L1 close vr cpr}, immediately implies \eqref{ene ur controlled by Pr}, which completes the proof of the lemma.
\end{step}
\end{proof}

Now we are ready to complete the proof of Theorem \ref{thm:main}.

\begin{proof}[Proof of Theorem \ref{thm:main}.] Let $u$ be the entire minimizing solution with a quadruple junction structure obtained in Proposition \ref{prop:existence}. For any large $R$, one can choose $Q_R\in O(3)$ such that 
\begin{equation*}
    \|u_R-u_{Q_R\T}\|_{L^1(B_1)}\to 0\quad \text{as }R\to\infty.
\end{equation*}
Since 
\begin{equation*}
    \|u_{R}-u_{Q_{RL}\T}\|_{L^1(B_L)}=L^3\|u_{RL}-u_{Q_{RL}\T}\|_{L^1(B_1)}\to 0,
\end{equation*}
we have 
\begin{equation*}
    \|u_{Q_R\T}-u_{Q_{RL}\T}\|_{L^1(B_1)}\to 0,
\end{equation*}
which together with the homogeneity of $\T$ implies 
\begin{equation*}
    \|u_R-u_{Q_R\T}\|_{L^1(B_L)}\to 0\quad \text{as }R\to\infty,
\end{equation*}
for any $L>1$. This together with \eqref{weighted ur pr 2} implies 
\begin{equation*}
    u_{\cp_R}(Q_R x)\,\xrightarrow{\, L^1_{loc}(\BR^3)\, }\, u_{\T}(x).
\end{equation*}
By \eqref{est:almost min par}, $\cp_R$ is an almost minimizing partition. We can apply the improved convergence theorem of Leonardi-Maggi \cite[Theorem 3.2]{LeonardiMaggi2017} to conclude that for every sufficiently large $R$, there is a quadruple junction point $z_R$ of $\cp_R$ such that $z_R\to 0$. Moreover, \cite[Theorem 3.2]{LeonardiMaggi2017} further gives the local $C^{1,\alpha}$ diffeomorphism between $\cp_R$ and the tangent quadruple partition at $z_R$. In particular, there exist $r_0,C>0$, $\alpha\in(0,1)$, $A_R\in O(3)$ and a $C^{1,\alpha}$-diffeomorphism $\Phi_R$ on $B_{r_0}(z_R)$ satisfying
\begin{equation}
    \label{C1alpha diffeo}
    \begin{split}
   &\ \  \Phi_R(z_R)=0,\qquad D\Phi_R(z_R)=I,\\
&\qquad\|D\Phi_R\|_{C^\alpha(B_{r_0}(z_R))}\le C,\\
&u_{\mathcal P_R}(x)=u_{A_R\mathcal T}(\Phi_R(x))
\quad x\in B_{r_0}(z_R),
    \end{split}
\end{equation}
where $r_0,\alpha,C$ are independent of $R$. For the rest of the proof, we will use $A_R\T$ as the  approximating junction profile in place of $Q_R\T$.

Next we claim that there exists $C_1>0$ such that 
\begin{equation}\label{est:zR}
  |z_R|\leq C_1R^{-1/12}.  
\end{equation}
Indeed, fix a large constant $M$. By \eqref{L1 appr large scale}, we have 
\begin{align*}
    &\f{1}{M^3R^{-1/4}}\int_{B_{MR^{-1/12}}} |u_{\cp_R}-u_{Q_{MR^{11/12}}\T}|\,dx \\
    \leq & \f{1}{M^3R^{-1/4}}\int_{B_{MR^{-1/12}}}|u_{\cp_R}-u_R|\,dx +  \f{1}{M^3R^{-1/4}}\int_{B_{MR^{-1/12}}}|u_{Q_{MR^{11/12}}\T}-u_R|\,dx\\
    \leq &\frac{C}{M^3} + \|u_{MR^{11/12}}-u_{Q_{MR^{11/12}}\T}\|_{L^1(B_1)}=\frac{C}{M^3} + o(1).
\end{align*}
Given $M$ sufficiently large, each phase of $\cp_R$ occupies a positive definite portion in $B_{MR^{-1/12}}$. Using \eqref{C1alpha diffeo}, $\Phi_R(B_{MR^{-1/12}})\subset B_{CMR^{-1/12}}(\Phi_R(0))$ meets all four chambers of $A_R\T$. An elementary geometric argument implies $|\Phi_R(0)|\leq CMR^{-1/12}$. Since $\Phi_R$ is locally bi-Lipschitz, $|z_R|\leq C(|\Phi_R(0)-\Phi_R(z_R)|)\leq CM R^{-1/12}$, which justifies the claim. 

Take sufficiently large $R$ such that $C_1R^{-1/12}\leq \f18R^{-1/24}$. \eqref{C1alpha diffeo} and \eqref{est:zR} imply that for $x\in B_{R^{-1/24}}$, 
\begin{align*}
    &|\Phi_R(x)-x|=|\Phi_R(x)-(x-z_R)-z_R|\\
    &\qquad\quad\leq |z_R|+C|x-z_R|^{1+\alpha}\leq CR^{-\f{1+\alpha}{24}}
\end{align*}
Consequently,
\begin{align}
    \label{close par} &\{x\in B_{R^{-1/24}}: u_{\cp_R}(x)\neq u_{A_R\T}(x)\}\subset \{x\in B_{R^{-1/24}}: \dist(x,\pa (A_R\T))\leq CR^{-\f{1+\alpha}{24}}\},\\
    \label{close L1} &\qquad\qquad \qquad\int_{B_{R^{-1/24}}} |u_{\cp_R}-u_{A_R\T}|\,dx\leq CR^{-\f{3+\alpha}{24}}.
\end{align}
Utilizing \eqref{L1 appr large scale} again we have 
\begin{equation}\label{uR uART}
\begin{split}
    \fint_{B_{R^{23/24}}}|u-u_{A_R\T}|\,dx&=\fint_{B_{R^{-1/24}}}|u_R-u_{A_R\T}|\,dx\\
    &\leq \f{C}{R^{-1/8}} \left(\int_{B_1}|u_R-u_{\cp_R}|\,dx +\int_{B_{R^{-1/24}}} |u_{\cp_R}-u_{A_R\T}|\,dx\right)\\
    &\leq CR^{1/8}(CR^{-1/4}+CR^{-\f{3+\alpha}{24}})\\
    &\leq CR^{-\f{\alpha}{24}}.
\end{split}
\end{equation}
This allows us to compare the  approximating junctions at comparable scales. We have 
\begin{equation}\label{comp AR A2R}
\begin{split}
    \fint_{B_1}|u_{A_R\T}-u_{A_{2R}\T}|\,dx=& \fint_{B_{R^{23/24}}}|u_{A_R\T}-u_{A_{2R}\T}|\,dx\\
    \leq   &\fint_{B_{R^{23/24}}}|u-u_{A_R\T}|\,dx +  \fint_{B_{R^{23/24}}}|u-u_{A_{2R}\T}|\,dx\\
    \leq & \fint_{B_{R^{23/24}}}|u-u_{A_R\T}|\,dx + 8 \fint_{B_{(2R)^{23/24}}}|u-u_{A_{2R}\T}|\,dx\\
    \leq & CR^{-\f{\alpha}{24}}
\end{split}
\end{equation}
Take sufficiently large $R_0$ and set $R_j:=2^jR_0$. \eqref{comp AR A2R} implies for any $k<l$, 
\begin{equation}\label{arj cauchy seq}
    \fint_{B_1}|u_{A_{R_k}\T}-u_{A_{R_l}\T}|\,dx\leq CR_k^{-\f{\alpha}{24}}\left(\sum_{j=0}^{l-k-1} 2^{-\f{j\alpha}{24}}\right)\leq CR_k^{-\f{\alpha}{24}}. 
\end{equation}
$(A_{R_j})_{j=0}^\infty$ is Cauchy in $O(3)$ and hence converges to some $A_\infty\in O(3)$. Letting $l\to\infty$ in \eqref{arj cauchy seq} gives 
\begin{equation}\label{ark ainfty}
     \fint_{B_1}|u_{A_{R_k}\T}-u_{A_{\infty}\T}|\,dx \leq CR_k^{-\f{\alpha}{24}}.
\end{equation}
For sufficiently large $R$, one can choose $k$ such that $2^kR_0\leq R<2^{k+1}R_0$. Arguing as in \eqref{comp AR A2R} and using \eqref{ark ainfty} we conclude that 
\begin{equation}
    \|u_{A_R\T}-u_{A_\infty\T}\|_{L^1(B_1)} \leq CR^{-\f{\alpha}{24}}.
\end{equation}
This, together with \eqref{uR uART}, implies 
\begin{equation*}
    \|u_{R^{23/24}}-u_{A_\infty\T}\|_{L^1(B_1)}\leq CR^{-\f{\alpha}{24}},
\end{equation*}
which gives \eqref{main thm:conv rate} by taking $\gamma=\f{\alpha}{23}$. The proof of Theorem \ref{thm:main} is complete.

\end{proof}

\noindent \textbf{Declaration of AI usage.} The author used OpenAI's ChatGPT 6.2 to assist in refining and checking mathematical arguments and polishing language. In particular, ChatGPT assisted with the proof of Proposition 4.1 by introducing the weighted energy $J_R^w$ and $J_0^w$ to simplify the lengthy comparison argument due to the difficulty of matching the boundary data. Also it assisted with the construction of the partition $\F_R$ from $u_R$ in Section 4. All mathematical arguments and proofs presented in the manuscript were independently written and checked by the author. The author will take full responsibility for the content of this paper.

\bibliographystyle{acm}
\bibliography{quadruple.bib}
\end{document}